 \documentclass[11pt,letterpaper]{amsart}
\usepackage{amsmath, amsfonts, amssymb}
\usepackage{eucal}
\usepackage{mathrsfs}
\usepackage{latexsym}
\usepackage{cite}
\usepackage{bbm}        % for `\mathbbm' command
\usepackage{bm}         % for '\bm' command
\usepackage{mathtools}
\usepackage{relsize}
\usepackage{etoolbox}
\usepackage{hyperref}
\usepackage{graphicx}
\usepackage{fancyhdr, float}
\usepackage{array}
\usepackage{esint}
\usepackage{tikz}

\usepackage{comment}
\usepackage{todonotes}
\usepackage{titlecaps}
\numberwithin{equation}{section}
\theoremstyle{plain}

\def\bl{\begin{lemma}}
\def\el{\end{lemma}}
\def\bc{\begin{corollary}}
\def\ec{\end{corollary}}
\def\bt{\begin{theorem}}
\def\et{\end{theorem}}

\newcommand{\vol}{\operatorname{vol}}

\newcommand{\thh}{\mathcal{H}}
\newcommand{\kn}{\mathcal K^n}
\def\bp{\begin{proposition}}
\def\ep{\end{proposition}}
\def\be{\begin{equation}}
\def\ee{\end{equation}}
\def\baa{\begin{align*}}
\def\eaa{\end{align*}}

\newcommand{\wt}{\widetilde}

\newcommand{\sn}{S^{n-1}}

\newcommand{\tr}{\mathbb R}
\newcommand{\rn}{\mathbb R^n}

\newcommand{\tk}{\mathcal{K}}

\newcommand{\tH}{\mathcal{H}}
\newcommand{\hn}{\mathcal{H}^{n-1}}

\newcommand{\st}{\scriptstyle}

\newcommand{\bu}{\pmb{\nu}}
\newcommand{\lsub}[1]{\hskip -1.5pt\lower.5ex\hbox{$_{#1}$}}

\newcommand{\rbo}{\mathbb R}
\newcommand{\cn}{\mathcal C^n}
\newcommand{\kno}{\mathcal K_o^n}
\newcommand{\bi}{\item[\raisebox{1pt}{$\st\bullet$}]}

\newcommand{\blb}{\raise.3ex\hbox{$\scriptstyle \pmb \lbrack$}}
\newcommand{\sblb}{\raise.1ex\hbox{$\scriptscriptstyle \pmb \lbrack$}}
\newcommand{\brb}{\raise.3ex\hbox{$\scriptstyle \pmb \rbrack$}}
\newcommand{\sbrb}{\raise.1ex\hbox{$\scriptscriptstyle \pmb \rbrack$}}

\def\bd{\begin{definition}}
\def\ed{\end{definition}}

\newtheorem{thm}{Theorem}[section]

\newtheorem*{prob}{Problem}
\newtheorem{lem}[thm]{Lemma}
\newtheorem{cor}[thm]{Corollary}

\theoremstyle{remark}
\newtheorem{rem}{Remark}

\theoremstyle{definition}
\newtheorem{definition}{Definition}

\newcommand{\tn}{\mathbb{N}}

\DeclareMathOperator{\Int}{int}
\DeclareMathOperator{\relint}{relint}

\newcommand{\absv}[1]{\left|{#1}\right|}

\begin{document}

\title[\normalsize Intersection Measures and Their Minkowski Problems]
{\large Intersection Measures and Their Minkowski Problems}

\author[X. Meng]{Xinfa Meng}
%\address{Department of Mathematics,
%Shanghai University,
%Shanghai, China}
%\email{mxf2023@shu.edu.cn}
\address{Department of Mathematics,
Syracuse University,
Syracuse, USA}
\email{xmeng24@syr.edu}

\author[D. Xi]{Dongmeng Xi}
\address{Department of Mathematics,
Shanghai University,
Shanghai, China}
\email{dongmeng.xi@live.com}

\author[D. Yang]{Deane Yang}
\address{Department of Mathematics,
Courant Institute,
New York University, USA}
\email{deane.yang@nyu.edu}

\author[G. Zhang]{Gaoyong Zhang}
\address{Department of Mathematics,
Courant Institute,
New York University,  USA}
\email{gaoyong.zhang@nyu.edu}

\maketitle

\begin{abstract}
This paper introduces a general family of geometric measures of convex bodies,
called intersection measures. It includes the recently discovered chord measures
and has the classical area measures of Aleksandrov-Fenchel-Jessen as limiting cases.
The intersection measures are constructed from the intersection integrals of
convex bodies and random flats in integral geometry.
Variational formulas of intersection integrals and measures are proved.
The intersection Minkowski problems for intersection measures are solved.
\end{abstract}

\section{Introduction}

Quermassintegrals are the elementary mixed volumes in the Brunn-Minkowski theory of convex bodies in $\rn$.
They are natural extensions of volume, surface area, and mean width and are fundamental geometric functionals
over convex bodies. From the integral-geometric viewpoint, the $k$th quermassintegral $W_k(K)$ of a convex body
$K$ in $\rn$ can be defined by
\[
W_k(K) = {\st \frac{\omega_n}{\omega_{n-k}}}\int_{K\cap \xi_k \neq \emptyset} d\xi_k, \ \ \ k=0, 1, \ldots, n-1,
\]
where $\xi_k$ is a random $k$-dimensional plane in $\rn$, $d\xi_k$ is the appropriately normalized
invariant measure, and $\omega_j$ denotes the volume of the $j$-dimensional unit ball.
Then $W_0(K)=V(K)$ is the volume of $K$ and $nW_1(K)=S(K)$ is the surface area of $K$.

Differentials of quermassintegrals are convex geometric measures, called area measures and defined
by the following differential formula,
\begin{equation}\label{qm1}
\frac d{dt} \Big|_{t=0^+} W_{k}(K+tL)= {\st \frac{n-k}n} \int_{S^{n-1}}h_L(v) dS_{n-k-1}(K,v), \ \ \ k=0, 1, \ldots, n-1,
\end{equation}
where  $S_{n-k-1}(K,\cdot)$  is a Borel measure on the
unit sphere $\sn$ called the $(n-k-1)$-th area measure of $K$ and introduced by Aleksandrov and Fenchel,
and $h_L$ is the support function of convex body $L$.

Area measures are fundamental geometric measures of convex bodies.
They are the extended notions of curvature elementary symmetric functions, that is,
the elementary symmetric functions of principal curvatures. In fact,
when $K$ has a  $C^2$ boundary, there is the formula,
\begin{equation*}
	S_{n-k-1}(K, \eta)  = \int_{\nu_K^{-1}(\eta)} H_{k}(z) \, d\hn(z),  \ \ \ \text{Borel set}\  \eta\subset \sn,
	\end{equation*}
where $\nu_K$ is the Gauss map, and
\[ H_k(z) = {\st \frac1{\binom{n-1}{k}}} \sum_{1\le i_1<\cdots < i_k\le n-1} \kappa_{i_1}\cdots \kappa_{i_k}\]
 is the $k$-th curvature elementary symmetric function, that is, the $k$-th elementary symmetric function of
 the principal curvatures at $z\in \partial K$. We denote by $\tH^j$ the $j$-dimensional Hausdorff measure.

When $K$ is a polytope, there is the formula,
\[ S_{n-k-1}(K,\eta)  = {\st\frac1{\binom{n-1}{k}}} \sum_{F} \tH^{n-k-1}(F) \tH^{k}(N_F\cap\eta),
 \ \ \ \text{Borel}\  \eta\subset \sn,\]
 where $F$ denotes any $(n-k-1)$-dimensional face of $K$ and $N_F$ is the set of unit outer normal vectors of $F$.
For detailed discussions on quermassintegrals and area measures, see Schneider's book \cite{S14}.

The Minkowski problem is the problem of prescribing the surface area measure $S_{n-1}(K, \cdot)$,
and the Christoffel problem is the problem of prescribing the area measure $S_1(K, \cdot)$. Both problems
and their solutions are classical, see Schneider \cite{S14} and Firey \cite{F68}.
The problem of prescribing the area measure
$S_{n-k-1}(K, \cdot)$, $2\le k \le n-3$, in $\rn$, $n\ge 4$, is called the Christoffel-Minkowski problem,
which is a long standing open problem, see Firey \cite{F70}, Guan-Ma \cite{GM03}, and the survey \cite{HYZ-survey}.

Integral geometry studies geometric properties through sections, projections and integral formulas, see for example, \cite{San,G06book,SW}.
Motivated by exploring connections between convex and integral geometry,
in this paper, we study more general geometric functionals and geometric measures than quermassintegrals
and area measures.
We consider the {\it intersection integral},
	\begin{equation}\label{s1}
		W_{k,q}(K)=\int_{K\cap \xi_k \neq \emptyset}\vol_k^q (K\cap \xi_k)\, d\xi_k, \ \ \
k=0, 1, \ldots, n-1, \  -\frac1k <q,
	\end{equation}
where \(\vol_k (K\cap \xi_k)\) denotes the $k$-dimensional volume of $K\cap \xi_k$. The normalization of the Haar measure $d\xi_k$ on the affine Grassmannian is given in \eqref{1.2}.
We list several important cases of this intersection integral:
\begin{itemize}
\bi $q=0$. It is the quermassintegral, $W_{k,0}(K) = {\st\frac{\omega_{n-k}}{\omega_n}} W_k(K)$,
which gives the main geometric
invariants in the Brunn-Minkowski theory.

\bi $q=1$. It is the volume, $W_{k,1}(K)= V(K)$.

\bi $q=n+1$. The intersection integral $W_{k, n+1}(K)$ is an affine invariant.

\bi $k=0$. It is the volume, $W_{0,q}(K) = V(K)$, because $\xi_0$ is a random point.

\bi $k=1$. The intersection integral $W_{1,q}(K)=I_q(K)$ is the chord integral of
convex bodies and random lines, which gives a main family of integral geometric invariants
in integral geometry, see \cite{San, Ren}.
\end{itemize}
These examples show that the intersection integral is fundamental in both convex and integral geometry.

The first aim of this paper is to construct a general family of convex geometric measures
and to establish the differential formula of the intersection integral.
We introduce the convex geometric measure $F_{k,q}(K,\cdot)$
so that the one-sided differential formula \eqref{qm1} can be generalized to a two-sided
differential formula of the intersection integral. Note that the two-sided differential formula
is critical for finding the variational structure of the intersection integral.

The special case of $k=1$ for the chord integral $W_{1,q}(K)=I_q(K)$ has been done in \cite{LXYZ2020}.
There it actually proved the stronger differential formula (with both left and right hand
sides derivatives),
 \begin{equation}\label{qm2}
\frac d{dt} \Big|_{t=0} W_{1, q}(K_t)=\int_{S^{n-1}} h_L(v) dF_{1,q}(K,v), \ \ \ q>0,
\end{equation}
where $K_t=\{x\in\rn : x\cdot v \le h_K(v)+ t h_L(v), v\in\sn\}$ is the Wulff shape, when $|t|< \delta$
for some small $\delta>0$. Obviously, $K_t = K+ tL$ when $t>0$. The special case of $q=1$,
\eqref{qm2} is Aleksandrov's differential formula for volume, which is crucial for solving the classical
 Minkowski problem by variational method. Similarly, the formula \eqref{qm2} is critical for solving the chord
 Minkowski problem by variational method.
 This paper proves the general differential formula for $W_{k, q}$.
 Compared to the case of $k=1$, the general case is more complicated.
 Many new technical details need to be handled.
 We remark that proving the differential formula with two-sided
 derivative is highly nontrivial
 because of non-smoothness of general convex bodies. In the classical Brunn-Minkowski theory of
 convex bodies, Aleksandrov's differential formula for volume was shown by using an important
  mixed volume inequality, and no such differential formulas were proved for other geometric functionals
  for a long time.
 Then the landmark paper \cite{HLYZ} proved the differential formula for dual quermassintegrals.
Techniques developed in \cite{HLYZ} have been used to show several new differential formulas,
see for example, \cite{BLYZZ1, CLWX2022, HXZadv, LXYZ2020, Zhao17jdg, LYZ18adv}.
These developments have been instrumental for the creation of the
theory of geometric measure equations of convex bodies.

\begin{thm}\label{df1}
	Let \(K\)  and $L$ be convex bodies in $\rn$, $k=0, 1, \ldots, n-1$, and $q > 0$. Then
there exists a unique Borel measure $F_{k,q}(K,\cdot)$ on $\sn$, called the intersection measure of $K$,
so that
	\begin{equation}
		\frac{d}{dt}\Big|_{t=0}W_{k,q}(K_t)=\int_{S^{n-1}} h_L(v)\, dF_{k,q}(K,v). \label{qm3}
	\end{equation}
Moreover, there is the integral formula,
        \begin{equation}\label{df2}
		W_{k,q}(K)=\frac{1}{n+k(q-1)}\int_{S^{n-1}}h_K(v)dF_{k,q}(K,v).
	\end{equation}
\end{thm}

When $k=1$, Theorem \ref{df1} was proved in \cite{LXYZ2020}. The measure $F_{1,q}$ is the
$q$-th chord measure.
It was also shown in \cite{LXYZ2020} that
\[
F_{1, q}(K, \cdot) \to c_n S_{n-2}(K,\cdot)  \ \ \text{weakly as } q\to 0^+,
\]
when $K$ has a $C^2$ boundary with positive curvature, where $c_n$ is some constant depending on $n$.
It can be shown that
\[
F_{k, q}(K, \cdot) \to c_{n,k} S_{n-k-1}(K,\cdot) \ \ \text{weakly as }  q\to 0+,
\]
when $K$ has a $C^2$ boundary with positive curvature, where $c_{n,k}$ is some constant depending on $k, n$.
Therefore, we define
\[
F_{k,0}(K,\cdot) = c_{n,k} S_{n-k-1}(K,\cdot), \ \  k=0, 1, \ldots, n-1.
\]
Thus, intersection measures $F_{k, q}(K,\cdot)$ include both area measures $S_{n-k-1}(K,\cdot)$
and chord measures $F_{1,q}(K,\cdot)$ as special cases.
They also include the affine-covariant geometric measures $F_{k, n+1}(K,\cdot)$, while
the surface area measure $S_{n-1}(K,\cdot)=c F_{0, n+1}(K,\cdot)$ is the only known such
measures.

The main problem of studying a geometric measure of a convex body is the Minkowski problem of the
geometric measure, that is,
the characterization problem or prescribing problem of a geometric measure:
{\it given a measure on the unit sphere, what
are the necessary and sufficient conditions so that it is a specific geometric measure of a convex body?}
The old Minkowski and Christoffel problems are classical Minkowski problems, beginning with the works of Minkowski \cite{Minkowski97}, Aleksandrov \cite{Alek39} and Christoffel \cite{Christoffel65}.
For more than a century, the study of Minkowski problems has long involved methods from nonlinear PDEs and geometric analysis, see for example,
\cite{CHZ19,ChenLi21,ChengYau,F74,GLW,HXZadv,LSW,STW04}.
This has developed into an important theory---the theory of geometric measure equations for convex bodies.
The survey article in the Bulletin of AMS \cite{HYZ-survey} gives a comprehensive description of the main part
of this theory, namely, Minkowski problems for geometric measures.

The second aim of this paper is to make a new contribution to geometric measure equations of convex bodies
by solving the Minkowski problem for intersection measures.

\begin{prob}[Intersection Minkowski Problem]
Given a non-zero finite Borel measure on $\sn$, what
are the necessary and sufficient conditions for the existence of a convex body
so that it is a solution to the intersection measure equation
\begin{equation}\label{ime}
F_{k, q}(K,\cdot) = \mu\, ?
\end{equation}
\end{prob}

The case of $q=0$ of the intersection Minkowski problem is the unsolved Christoffel-Minkowski problem.
The case of $k=1$ is the chord Minkowski problem solved recently by Lutwak-Xi-Yang-Zhang \cite{LXYZ2020}.
We solve the intersection Minkowski problem for the case of $q>0$.

\begin{thm}\label{thm-sol}
	Let $\mu$ be a non-zero finite Borel measure on $\sn$, $k=0, 1, \ldots, n-1$, and $q > 0$.
Then the  intersection measure equation
\[
F_{k,q}(K,\cdot)=\mu
\]
has  a convex body solution
	if and only if $\mu$ is not concentrated on any closed hemisphere and
	\begin{equation}
		\int_{\sn}v d\mu(v)=0. \label{centroid of mu}
	\end{equation}
\end{thm}

It can be shown that the intersection measure $F_{k,q}(K,\cdot)$ converges to the area measure
$S_{n-k-1}(K,\cdot)$ as $q\to 0$ if $K$ has a smooth boundary with positive curvature.
Thus, the solution to the intersection Minkowski problem would give a new approach to
studying the long standing Christoffel-Minkowski problem.

When the given measure $\mu$ has a continuous density $f$, the intersection measure equation
can be written as a nonlocal Monge-Amp\`ere-type equation on $\sn$,
\begin{equation}\label{1.1}
q\wt M_{k, q-1}(\blb h\brb, \nabla h(v)) \det (\nabla_{ij} h(v) + h(v)\delta_{ij}) = f(v),
\end{equation}
where $\blb h\brb$ is the Wulff shape of $h$, $\nabla h$ is the gradient of $h$ in $\rn$  when $h$ extended
to $\rn$ as a homogeneous function of degree 1,  $\nabla_{ij}h$ is the Hessian of $h$ on $\sn$
with respect to the standard metric $\delta_{ij}$, and $\wt M_{k, q-1}(K, z)$, $z\in \partial K$,
is defined by the moment integral over the Grassmanian $G(n,k)$ with the invariant probability measure $\nu_k$,
\[
\wt M_{k, q-1}(K, z) = \int_{\xi\in G(n, k)} \text{vol}_k(K\cap(z+\xi))^{q-1}\, d\nu_k(\xi).
\]

Theorem \ref{thm-sol} gives the existence of solutions to the equation \eqref{1.1}. The uniqueness
and regularity of solutions to \eqref{1.1} are of great interest to study.

When $q\to 0$, it can be shown that $q\wt M_{k, q-1}(K, z) \to c H_k(z)$ for some constant $c>0$.
Thus, the Monge-Amp\`ere-type equation becomes the PDE of the Christoffel-Minkowski problem,
\[
\sigma_{n-k-1}(\nabla_{ij} h(v) + h(v)\delta_{ij}) = f(v),
\]
where $\sigma_{n-k-1}$ is the symmetric function $H_k/H_{n-1}$.

\section{Preliminaries}

\subsection{Basic Notations}

Depending on the context, $|\cdot|$ may denote absolute value, or the standard norm on
Euclidean $n$-space, $\rn$, or the length of a line segment, and occasionally the total mass
of a Borel measure on $\sn$. Since we will frequently deal with lower dimensional convex bodies,
we always view $\partial$ as an operator that relates a subset of $\rn$ with its relative boundary.
Denote $\Int\! A$ to be the interior of $A$ in the topology of $\rn$, and $\relint\! B$ to be the
relative interior of $B$ when $B$ lies in a lower dimensional Euclidean space.
For $x$ in a subspace $\xi$ of $\rn$, denote by $dx$ the Lebesgue measure in $\xi$.
For $v$ on the unit sphere in $\xi$, denoted by $dv$ the spherical Lebesgue measure.

Let $\mathcal C^n$ denote the collection of compact convex subsets of $\rn$. The collection of
{\it convex bodies}, denoted by $\mathcal K^n$, are the members of
$\mathcal C^n$ that have nonempty interiors. For $K\in \mathcal C^n$, the {\it support function} $h_K$
of $K$  is defined by
\[
h_K(x) = \max\{x\cdot y : y\in K\}, \ \ \  x\in \rn.
\]
The Hausdorff metric on $\mathcal C^n$ can be defined by
\[
d_\infty(K,L)=\max\{|h_K(v)-h_L(v)| : v\in \sn\}, \ \ \ K, L\in \mathcal C^n.
\]
The fact that the metric space $(\mathcal C^n,d_\infty)$ is locally compact is known as the
{\it Blaschke selection theorem.}
Let $\mathcal K^n_o$ be the collection of all convex bodies that contain the origin as an interior point,
and let $\mathcal K^n_e$ consists of the bodies in $\mathcal K^n_o$ that are symmetric about the origin.

For a subspace $\xi$ in $\rn$, let $P_\xi : \rn \to \xi$ be the  orthogonal projection onto $\xi$, and write
$K|\xi$ or $P_\xi K$ for the image of the convex set $K$ under $P_\xi$.
If $K\in\mathcal C^n$ is a subset of an  $i$-dimensional Euclidean space,
for its $i$-dimensional volume we will write $\vol_i(K)$.

\vspace{5pt}

\subsection{The Wulff Shape and the Generalized Gauss Map}

Let $h$ be a positive continuous function on $\sn$,
The {\it Wulff shape} $\blb h \brb$ determined by $h$, also known as the {\it Aleksandrov body} of $h$,
is the convex body defined by
\[
\blb h \brb = \{ x \in \rn : \text{$x\cdot v \le h(v)$ for all $v\in \sn$} \}.
\]
Obviously, if $K$ contains the origin in its interior, then
\[
\blb h_K \brb = K.
\]

Let $K\in\mathcal K^n$. For each $v\in \sn$, the hyperplane
\begin{equation*}
	H_K(v) = \{x \in \rn : x\cdot v = h_K(v)\}
\end{equation*}
is called the {\it supporting hyperplane to $K$ with unit (outer) normal $v$}.

For $\sigma\subset\partial K$, the {\it spherical image of $\sigma$} is defined by
\begin{equation*}
	\bu_K(\sigma) = \{v\in\sn : x\in H_K(v)\ \text{for some}\ x\in\sigma \} \subset\sn.
\end{equation*}
For $\eta\subset\sn$, the {\it reverse spherical image of $\eta$} is defined by
\[
\bu_K^{-1}(\eta)=\{ x\in \partial K : x\in H_K(v) \text{ for some } v\in \eta\} \subset \partial K.
\]

Let $ \sigma_K \subset \partial K$ be the set consisting of all $x\in \partial K$, for which the set
$\bu_K(\{x\})$, abbreviated as $\bu_K(x)$, contains more than a single element.
It is well known that $\hn (\sigma_K) = 0$
(see Schneider \cite{S14}, p.\ 84, or our discussion below).
The function
\begin{equation}\label{sim}
	\nu_K : \partial K \setminus  \sigma_K \to \sn,
\end{equation}
defined by letting $\nu_K(x)$ be the unique element in $\bu_K(x)$, for each
$x \in \partial K \setminus  \sigma_K $, is called the {\it generalized Gauss map}
of $K$ and is known to be continuous (see Lemma 2.2.12 of Schneider \cite{S14}).
The set $\partial K \setminus  \sigma_K$ is often abbreviated as
$\partial'\negthinspace K$.

\noindent

\vspace{5pt}

\subsection{Extended Radial and Support Functions}

The extended radial function
	$\rho\lsub{K,z}: \rn \setminus\{0\} \to \mathbb R$,
	of $K$ with respect to $z\in\rn$,  is defined for, $x\in\rn\setminus\{0\}$, by
	\begin{equation}\label{c1}
		\rho\lsub{K,z}(x) = \max \{\lambda\in\mathbb R : \lambda x \in K-z\}.
	\end{equation}
	If $\lambda x\notin K-z$, for all $\lambda\in\rbo$, then $\rho\lsub{K,z}(x)$ is defined to be 0.
	The function $\rho\lsub{K,z}$
	may assume negative values, but if $z\in\Int K$ then $\rho\lsub{K,z}$ is positive.

The extended support function $h_{K,z}: \rn \to \tr$ of $K$ with respect to $z\in \rn$,
is defined by
\begin{equation}\label{c1.1}
	h_{K,z}(x) = \max\{x \cdot y: y\in K - z\}, \ \ \ x \in \rn.
\end{equation}
As a mapping $(z,x) \mapsto h_{K,z}(x)$ the support function is continuous.
For the support function of $K$ with respect to the origin we frequently write $h_K$ rather than $h_{K,0}$. Trivially,
\[
h_{K,y+z}(x)=h_{K-y,z}(x)= h_K(x) -(y+z)\cdot x, \ \ \ \ \ x, y, z \in \rn.
\]

From the definition of the radial function, we see that $z+\rho\lsub{K,z}(u)u \in \partial K$,
for each $u\in S_z$, where
\[
	S_z=\{u\in \sn: K\cap (z+\mathbb Ru)\neq \varnothing \}.
\]
The definition of the support function now shows that for all $v\in \sn$,
\begin{align*}
	v\cdot (z+\rho\lsub{K,z}(u)u)&\le h_K(v),
	\shortintertext{that is,}
	\rho\lsub{K,z}(u)u\cdot v&\le h_{K,z}(v),
\end{align*}
with equality if and only if $v\in \bu_K(y)$,
where $y=z+\rho\lsub{K,z}(u)u$. When equality occurs,
$\rho\lsub{K,z}(u)$ and $h_{K,z}(v)$ have the same sign, and thus $u\cdot v\ge 0$. Moreover, $u\cdot v>0$
if $u$ is not on the boundary of $S_z$.

Obviously,
\[
h_{K,z}(v) = \sup \big\{\rho\lsub{K,z}(u)u\cdot v : u\in S_z \big\},
\]
and
\begin{equation}\label{c1.1.1}
	\rho\lsub{K,z}(u) = \inf \Big\{\frac{h_{K,z}(v)}{u\cdot v} : u\cdot v>0, v\in \sn\Big\}.
\end{equation}

\vspace{5pt}

\subsection{$X$-Ray and $k$-Plane Transforms}

The \emph{X-ray} and  \emph{k-plane transforms}  (see e.g. \cite{Kn89}) are   important  tools
in integral geometry and convex geometry, see for example, \cite{GZ99, Helgason, SW}. They are needed in the current work.
Given a convex body $K$,   the \emph{X-ray function}
$X_K(\cdot, \cdot):\rn\times \sn\rightarrow \mathbb{R}$ is defined by
\begin{equation}
	X_K(x,u) = \vol_1(K\cap (\tr u + x)).
\end{equation}
This can be extended to
the {\it $k$-plane function} $V_K(\cdot,\cdot) :  \rn \times G(n,k)  \to \tr$, which is defined by
\begin{equation}
V_K(x, \xi) = \vol_k(K\cap (\xi + x)), \ \ \ k=0, 1, \ldots, n-1,
\end{equation}
where $G(n,k)$ is the Grassmann manifold. When $k=0$, $\xi$ is the origin, and $V_K(x, \xi)$ is the
indicator function of $K$, that is $V_K(x, \xi)=1$ if $x\in K$ and  $V_K(x, \xi)=0$ otherwise.

Clearly,
\begin{equation}\label{kXf}
X_K(x,u) = X_K(P_{u^\perp}x,u), \ \ \ V_K(x, \xi) = V_K(P_{\xi^\perp}x, \xi).
\end{equation}

\vskip 5pt

\subsection{Graph Functions, Line-Free Directions,  and  Normal Vectors}

Let $u\in \sn$ be fixed. For simplicity, we always write $K_u = P_{u^\perp} K$ to denote the
orthogonal projection of $K$ onto $u^\perp$. We will also write   $(x,t)$ to denote the point
\[ (x,t) = x + tu, \quad {\rm when }~ x\in  u^\perp.\]

Then, the {\it upper} and {\it lower graph functions} $g^+,g^-:  K_u \to \tr$ are  defined such that
\[ K = \{ (x,t): ~ g^-(x) \le  t \le g^+(x),~ x\in K_u \}. \]
For $x\in K_u$, the points
\[ y^+ = (x,g^+(x)) \quad {\rm and} \quad y^- = (x,g^-(x)) \]
are exactly the {\it upper} and {\it lower} points of the chord $\partial K \cap (x+\tr u)$.

Clearly, $f$ is convex and $g$ is concave on $K_u$, and hence they are locally Lipschitz
in $\relint K_u.$ Hence, there exists an $\hn$-null set $O_{K_u}$, satisfying
$\partial K_u\subset O_{K_u}\subset K_u$, and such that
both $\nabla f(x)$ and  $\nabla g(x)$ exist on  $  K_u\setminus O_{K_u}$.
 Moreover, it can be easily shown that
\be \label{normal-gf} \nu_K(y^+) = \frac{(-\nabla g^+(x),1)}{\sqrt{1+|\nabla g^+(x)|^2}}
\quad {\rm and} \quad  \nu_K(y^-) = \frac{( \nabla g^-(x),-1)}{\sqrt{1+|\nabla g^-(x)|^2}},
\quad x\in \relint K_u\setminus O_{K_u}, \ee
are   the unique (outer) normal vectors  at $y^+$ and $y^-$, respectively.

We say $u\in \sn$ is a {\it line-free direction} of $K$, if $\partial K$ does not have a line
 segment parallel to $u$.  It is well-known that (see e.g. \cite[Theorem 2.3.1]{S14}) the line-free
 directions of each convex body $K$ are almost everywhere on $\sn$.

If $u$ is a line-free direction, which means that $g^+(x) = g^-(x), \quad \forall x\in \partial K_u$, then
\be
 \sigma_K \subset T_+(O_{K_u}) \cup T_-(O_{K_u}), \ee
where $T_+$ and $T_-$ are locally Lipschitz maps given by
\be  T_+(x) := y^+ = (x,g^+(x)), \quad T_-(x) := y^- = (x,g^-(x)). \ee
This again explains the fact that $\hn(\sigma_K)=0$.

We will frequently proceed a proof under the assumption that $\xi\in G(n,k)$ contains
a line-free direction $u$. In this case, for $x\in u^\perp$, we always denote $x=(x_1,x_2)$
to be the point  $x_1+x_2$ with the understanding $x_1\in \xi^\perp$ and $x_2\in \xi\cap u^\perp.$
Let $\nabla_{x_2}$ be the gradient w.r.t $x_2$, that is, the gradient in $\xi\cap u^\perp.$
It follows from the Fubini-Tonelli theorem that for  $\thh^{n-k}$-a.e. $x_1\in \xi^\perp$,
\[\thh^{k-1} \left(O_{K_u}\cap (\xi + x_1) \right) = 0.\]
It follows from this and \eqref{normal-gf} that, for $\thh^{n-k}$-a.e. $x_1\in \xi^\perp$, $\nu_K(y)$
exists for $\thh^{k-1}$-a.e. $y\in \partial K \cap (\xi+x_1)$, and can be represented as
\be  \nu_{K\cap (\xi+x_1) } (y^+) =  \frac{(-\nabla_{x_2}g^+(x_1,x_2),1) }{\sqrt{1+|\nabla_{x_2} g^+(x_1,x_2)|^2}}
 \quad   \nu_{K\cap (\xi+x_1) }(y^-) = \frac{(\nabla_{x_2}g^-(x_1,x_2),-1) }{\sqrt{1+|\nabla_{x_2} g^-(x_1,x_2)|^2}}, \ee
for  $\thh^{k-1}$-a.e. $x_2\in \xi\cap u^\perp$.

\vskip 10pt

\subsection{Area Formulas}

 Since $T^+$ and $T^-$ are locally Lipschitz, by an approximating (truncation) argument,
 for a line-free direction $u$ of $K$, there holds
\be\label{a-f1}
\int_{\partial K} F(y) d\hn(y) = \int_{K_u } F(y^+) \sqrt{1+|\nabla g^+(x)|^2} dx +
\int_{K_u } F(y^-) \sqrt{1+|\nabla g^-(x)|^2} dx.
\ee
Similarly, we have, for  $\thh^{n-k}$-a.e. $x_1\in \xi^\perp$,
\begin{align}\label{normal-kd}
	&\int_{\partial K\cap (\xi+x_1)} F(y) d\thh^{n-1-k}(y) \notag \\	
	 = & \int_{K_u\cap(\xi +x_1)} F(y^+) \sqrt{1+|\nabla_{x_2} g^+(x_1,x_2)|^2} dx_2 +
\int_{K_u\cap(\xi +x_1)} F(y^-) \sqrt{1+| \nabla_{x_2} g^-(x_1,x_2)|^2} dx_2.
\end{align}

\vskip 5pt

\subsection{Surface Area Measure and Cone Volume Measure}

Since the surface area measure $S(K,\cdot)$ of a convex body $K$ is defined as a
push-forward measure under the map $\nu_K$,
\[
S(K, \eta) =\mathcal H^{n-1}(\nu_K^{-1}(\eta)), \ \ \text{for any Borel set  } \eta \subset \sn,
\]
and $\hn(\sigma_K)=0$, it follows that,
for any Borel function $f:\sn\to \tr$,
\begin{equation}\label{xsm1}
	\int_{\partial \negthinspace K} f(\nu_K(x))\, d\hn(x) = \int_{\sn} f(v)\,dS(K,v).
\end{equation}

The cone volume measure $V(K, \cdot)$ of a convex body $K\in \kno$ is easily defined by using
the Gauss map
$\nu_K:\partial'\negthinspace K \to\sn$.
For each Borel set $\eta \subset \sn$,
\begin{equation}\label{cm}
	V(K, \eta) = \frac1n \int_{\nu_K^{-1}(\eta)}  y\cdot \nu_K(y) \, d\mathcal H^{n-1}(y).
\end{equation}
By this and \eqref{xsm1}, it follows that
\begin{equation}\label{cm1}
	dV(K, \cdot) = \frac1n h_K \, dS(K,\cdot).
\end{equation}
Cone volume has received increasing attention in the recent past. See e.g., \cite{BH16adv, BH17adv, BHP17jdg,
BLYZ13jams, CLZ, N07tams, PW12plms, Sta1, Sta2, X1, Zhu}.

\vspace{5pt}

\subsection{The Brunn-Minkowski Inequality}

For $K, L\in \cn$, the Minkowski sum $K+ L\in \mathcal C^n$ is defined by
\[K+ L=\{x+ y : x\in K,\ y\in L\}.\]

The volume functional, $V: \mathcal C^n \to [0,\infty)$,  satisfies the {\it Brunn-Minkowski inequality}:
For $K,L\in \mathcal C^n$
\[ V(K+L)^{1/n} \ge V(K)^{1/n} + V(L)^{1/n}.\]
If $K\in \kn$   and $\xi\in G(n,k)$,  considering the slices $K\cap(x+\xi)$, the Brunn-Minkowski inequality
implies the concavity of the function
\[ \xi^\perp \ni x \mapsto V_K(x, \xi)^{\frac1k},\]
which is also known as Brunn's concavity principle.

\section{Intersection Integral and Measure}

\subsection{Intersection Integral}

By \eqref{s1}, it follows immediately that intersection integral \(W_{k,q}\) is translation invariant, i.e.
\[W_{k,q}(K+x)=W_{k,q}(K),\quad\text{ for all }x\in\tr^n.\]
By using $d\xi_k=dxd\nu_k(\xi)$, we rewrite \eqref{s1}, for $k=0,1, \ldots, n-1$ and $q>-\frac{1}{k}$, as
\begin{equation}\label{1.2}
	W_{k,q}(K)=\int_{\xi\in G(n,k)}\int_{x\in K|\xi^\perp}\vol_k \left(K\cap(x+\xi)\right)^q \,
 dxd\nu_k(\xi),
\end{equation}
where \(K|\xi^\perp\) means the projection of $K$ onto ${\xi^\perp}$.
	When \(q\to 0\) and \(q\to 1\), there exists Crofton type formulas:
	\begin{gather}
		 W_{k,0}(K)={\st \frac{\omega_k\omega_{n-k}}{\binom{n}{k}\omega_n}}
V_{n-k}(K)={\st \frac{\omega_{n-k}}{\omega_n}} W_{k}(K)\quad\text{ and }\quad W_{k,1}(K)=V(K),
	\end{gather}
where $\omega_j$ denotes the volume of the $j$-dimensional unit ball,
and \(V_{n-k}\), $W_{k}$ denote, respectively, the classical intrinsic volume and quermassintegral.

By  Fubini's theorem, we have
\begin{align}\label{1.3}
	W_{k,q}(K)=&\int_{\xi\in G(n,k)}\int_{x\in K|\xi^\perp}\int_{y\in K\cap(x+\xi)}
\vol_k \left(K\cap(y+\xi)\right)^{q-1} \, dydxd\nu_k(\xi)\\
	=&\int_{\xi\in G(n,k)}\int_{z\in K}\vol_k \left(K\cap(z +\xi)\right)^{q-1} \, dz d\nu_k(\xi),
\end{align}
where $P_{\xi^\perp} z=x$.

We verify the finiteness of \(W_{k,q}\).
Let \(K\in\tk^n_o\). For a fixed $\xi\in G(n,k)$, we denote by \(S_{\xi^\perp} K\) the
\emph{symmetrization} of $K$ with respect to $\xi^\perp$, i.e.
\[
S_{\xi^\perp} K = \bigcup_{x\in K|\xi^\perp} B^{k}_{r(x)}(x)\quad\text{with}\quad \omega_{k}r(x)^{k}
= |K\cap (x + \xi)|,
\]
where \(B^{k}_{r(x)}(x)\) means the \(k\)-dimensional ball centered at $x$ with radius
being $r(x)$ and \(x+\xi\) being its ambient space. That is, we replace each intersection $K\cap(x+\xi)$
with the ball $B^{k}_{r(x)}(x)$.

Let $\rho_x= \rho_{S_{\xi^\perp} K}(\langle x\rangle)$, \(\langle x\rangle=x/|x|\).
For $x\in K|\xi^\perp$, we have $\rho_x \ge |x|$.
By the convexity of $S_{\xi^\perp}K$ and proportionality of similar right triangles, we have
\[
\frac{\rho_x -|x|}{\rho_x} \le \frac{r(x)}{r(o)}.
\]
Then replacing  $B^{k}_{r(x)}(x)$ with smaller concentric ball $B^{k}_{r_c(x)}(x)$,
we obtain a body $C_{\xi^\perp}K$ contained in $S_{\xi^\perp}K$, which is also symmetric with respect to
$\xi^\perp$,
\[
C_{\xi^\perp}K=\bigcup_{x\in K|\xi^\perp} B^{k}_{r_c(x)}(x), \quad \quad r_c(x)=
\frac{\rho_x -|x|}{\rho_x}r(o).
\]

\begin{lem}\label{fii}
Let	$k\in \{0,1,...,n-1\}$.
For $q>-\frac{1}{k}$ and \(K\in\mathcal{K}^n\), the intersection integral \(W_{k,q}(K)\) is finite.
\end{lem}

\begin{proof}
	Clearly, \(W_{k,q}(K)\) is finite when $k=0$ or \(q\geq0\). For the case \(-\frac{1}{k}<q<0\),
since \(W_{k,q}\) is translation invariant, we assume that $K$ contains the origin in its interior.
Let $\rho_{min}$ and $\rho_{max}$ be the minimum and the maximum of $\rho_K$ on \(S^{n-1}\).
For fixed $\xi\in G(n,k)$, we consider \(S_{\xi^\perp}K\) and \(C_{\xi^\perp}K\).	Note that
\(\rho_{min} B^n\subset K\subset\rho_{max} B^n\) and \(\rho_{min} B^n\subset S_{\xi^\perp} K\subset\rho_{max} B^n\).
For \(x\in K|\xi^\perp\), we have
	\begin{align*}
		\vol_k(K\cap(x+\xi))&=\vol_k(S_{\xi^\perp} K\cap(x+\xi)) \geq \vol_k(C_{\xi^\perp}K\cap(x+\xi))\\
		&=\left(\frac{ \rho_x -|x|}{ \rho_x }\right)^k
\vol_k(K\cap\xi) \geq
\left( \rho_x -|x|\right)^k\frac{\rho_{min}^{k}\omega_{k}}{\rho_{max}^{k}}.
	\end{align*}

	Denote \(c=(\rho_{min}/\rho_{max})^{k}\omega_{k}\). Switching \(x\) in \(K|\xi^\perp\) to polar coordinates
by expressing \(x\) as \(x = r\theta\), where \(\theta \in S^{n-1} \cap \xi^{\perp}\)
and \(0 \leq r \leq \rho_{S_{\xi^\perp} K}(\theta)\), we obtain that
\begin{align*}
W_{k,q}(K)=&\int_{G(n,k)}\int_{K|\xi^\perp} \vol_k(K\cap(x+\xi))^q dx d\nu_k(\xi)\\
\leq&\int_{G(n,k)}\int_{K|\xi^\perp} c^q \left( \rho_x -|x|\right)^{kq}dxd\nu_k(\xi)\\
=& c^q\int_{G(n,k)}\int_{S^{n-1}\cap\xi^\perp}
\int_{0}^{\rho_{S_{\xi^\perp} K}(\theta)}(\rho_{S_{\xi^\perp} K}(\theta)-r)^{kq} r^{n-k-1}drd\theta d\nu_k(\xi)\\
=&c^q\int_{G(n,k)}\int_{S^{n-1}\cap\xi^\perp}\rho_{S_{\xi^\perp} K}(\theta)^{n-k+kq}\int_{0}^{1}(1-t)^{kq}
t^{n-k-1}dtd\theta d\nu_k(\xi)\\
<&\infty.
\end{align*}
\end{proof}

\subsection{Intersection Measure} 	

For \(K\in\mathcal{K}^n\) and \(q>0\), let
\[
\widetilde{M}_{k,q}(K,y)=\int_{G(n,k)} V_K(y, \xi)^{q}d\nu_k(\xi), \ \ \ y \in \partial K.
\]
The {\it intersection measure} \(F_{k,q}(K,\cdot)\) is the finite Borel measure on \(S^{n-1}\) defined by
	\begin{equation}\label{def measure}
		F_{k,q}(K,\eta)=q\int_{\nu_K^{-1}(\eta)} \widetilde{M}_{k,q-1}(K,y)d\tH^{n-1}(y), \quad
\text{ Borel set }\eta\subset S^{n-1}.
	\end{equation}

When $q=1$, $F_{k, 1}$ is the surface area measure. When $k=1$, $F_{1, q}$ is the family of chord measures.

	For \(K\in\mathcal{K}^n\) containing the origin (but not necessarily in its interior),
the {\it cone intersection measure} \(G_{k,q}(K,\cdot)\) is the finite Borel measure on \(S^{n-1}\) defined by
	\begin{equation}\label{def cone measure}
		G_{k,q}(K,\eta)=\frac{q}{n-k+kq}\int_{\nu_K^{-1}(\eta)} (y\cdot\nu_K(y))
\widetilde{M}_{k,q-1}(K,y) d\tH^{n-1}(y), \quad\text{ Borel set }\eta\subset S^{n-1}.
	\end{equation}

When $q=1$, $G_{k, 1}$ is the cone volume measure, up to a constant factor.

By
\[
V_{K+z}(y+z, \xi) = V_K(y, \xi) \ \ \text{and hence}\ \ \widetilde{M}_{k,q-1}(K+z,y+z) = \widetilde{M}_{k,q-1}(K,y),
\]
we have
\begin{align*}
F_{k,q}(K+x, \eta)&= q \int_{\nu_{K+z}^{-1}(\eta)} \widetilde{M}_{k,q-1}(K+z,y+z)d\tH^{n-1}(y+z)\\
&=q \int_{\nu_K^{-1}(\eta)} \widetilde{M}_{k,q-1}(K,y)d\tH^{n-1}(y).
\end{align*}
Thus, intersection measure $F_{k,q}(K,\cdot)$ is translation invariant,
\begin{equation}\label{imti}
F_{k,q}(K+z,\eta)= F_{k,q}(K,\eta), \quad z\in \rn, ~\text{Borel set }~\eta \subset \sn.
\end{equation}

As a push-forward measure, the formula of changing variables holds,
\begin{equation}\label{3.1}
 \int_{\sn} f(v)  dF_{k,q}(K,v) = q\int_{\partial K} f(\nu_K(y)) \widetilde{M}_{k,q-1}(K,y)d\tH^{n-1}(y),
 \end{equation}
for all integrable Borel function $f$.
In Section \ref{sec-4}, we will show that $F_{k,q}(K,\cdot)$ is indeed  finite, and that
the total mass of $G_{k,q}(K,\cdot)$ is exactly $W_{k,q}(K)$.

When $K$ has $C^2$ smooth boundary with positive Gauss curvature, then
$d\tH^{n-1}(y)$ is $H_{n-1}(\nu_K^{-1}(v)) dv$ with $y=\nu_K^{-1}(v)$, and hence
\eqref{3.1} can be written as
\[
 \int_{\sn} f(v)  dF_{k,q}(K,v) = q\int_{\sn} f(v) \widetilde{M}_{k,q-1}(K, \nu_K^{-1}(v))
 H_{n-1}(\nu_K^{-1}(v))\, dv.
\]
It follows that
\begin{equation}\label{3.2}
dF_{k,q}(K,v) = q \widetilde{M}_{k,q-1}(K, \nu_K^{-1}(v)) H_{n-1}(\nu_K^{-1}(v))\, dv.
 \end{equation}
By \eqref{3.2}, the intersection measure equation \eqref{ime} becomes the nonlocal Monge-Amp\`ere
equation \eqref{1.1}.

\section{A Divergence-Type Formula for the $k$-Plane Function}\label{sec-4}

This section establishes a divergence-type formula for the $k$-plane function.
Recall that, we say $u\in \sn$ is a {\it line-free direction} of $K$, if $\partial K$
does not have a line  segment parallel to $u$.  The line-free directions of each convex body $K$
are almost everywhere on $\sn$.

\begin{thm}\label{div-local}
Let $K\in\kn$, and let \(\xi\in G(n,k)\) be a subspace that contains at least one line-free direction of $K$. Then,
\begin{equation}\label{div1}
\int_{x \in K|\xi^\perp} V_K(x,\xi)^q \,dx
=\frac{q}{n-k+kq}\int_{y\in \partial K} V_K(y, \xi)^{q-1}y\cdot \nu_K(y) \,d\hn(y).
\end{equation}
\end{thm}

We need several measure-theoretic lemmas.
The following Lemma \ref{freesec} shows that the subspace $\xi$ in Theorem \ref{div-local} is $\nu_k$ a.e.
Therefore, in the following context of this section, we fix such a subspace \(\xi\in G(n,k)\) and calculate
the inner integral of \eqref{1.2}, that is, the integral on the left-side of \eqref{div1}.

\begin{lem}\label{freesec}
	Let $\mathcal A\subset G(n,k)$ be the set of $k$-dimensional subspaces that do not contain any line-free directions of $K$.
Then, $\nu_k(\mathcal A)=0$.
\end{lem}

\begin{proof}
	  Denote by $U\subset \sn$ the set of directions that are not line-free of $K$.
Note that  $\hn(U)=0$  (see e.g. \cite[Theorem 2.3.1]{S14}).   Then, $\mathcal A$ can be interpreted as
		\begin{align*}
			\mathcal A =&\{\xi\in G(n,k):\xi \text{ has no line-free directions}\}\\
			=&\{\xi\in G(n,k):\xi\cap \sn \subset U\}.
		\end{align*}
		We have to show $\nu_k(\mathcal A)=0$.
		
		If $\mathcal A=\emptyset$, we are done. Otherwise, take $\zeta\in \mathcal A$, and $w\in \zeta\cap\sn \subset U$.
Notice that
\[
\{\varphi\in SO(n):\varphi\zeta\in \mathcal A\}\subset \{\varphi\in SO(n):\varphi w\in U\}.
\]
Denote by $\nu$ the  probability Haar measure on $SO(n)$, and recall that $\nu_k$ is actually the pushforward measure
via the quotient map,  when viewing $G(n,k)$ as a homogeneous space. Therefore,
		\begin{align*}
			\nu_k(\mathcal A)= & \nu(\{\varphi \in SO(n):\varphi \zeta\in \mathcal A\})\\
			\le & \nu(\{\varphi \in SO(n):\varphi w\in U\})\\
			=& \frac{\hn(U)}{|\sn|}=0.
		\end{align*}
	\end{proof}

  For simplicity, for every \(\xi\in G(n,k)\) and \(x\in\tr^n\), denote by \(K(x,\xi)\) the intersection
  \(K\cap(\xi+x)\). Recall that $\partial$ means the relative bountary, so $\partial K(x,\xi) = \partial K \cap (\xi+x)$.

Let \(x\in K|\xi^\perp\). When the dimension of \(K(x,\xi)\) is less than $k$, we can drop such $x$
in the integral of \eqref{1.2}. In fact, such $x$ must be contained in \(\partial (K|\xi^\perp)\),
which is an $\tH^{n-k}$-null set. It is also easy to see that \(V_K(x,\xi)>0\) for each
\(x\in\relint (K|\xi^\perp)\). When the dimension of \(K(x,\xi)\) equals $k$, $ K(x,\xi) $
as a lower dimensional convex body in the ambient space \(x+\xi\), has a unique outer unit normal
for $ \tH^{k-1} $-a.e. $y\in \partial K(x,\xi)$,
denoted by \(\nu_\xi(y)\). Recall that in Preliminaries (see \eqref{normal-kd}) we have
discussed its representations.

Now for \(x\in K|\xi^\perp\), by applying the divergence theorem on intersection $K(x,\xi)$,
we represent the inner integral of \eqref{1.2} in the following form,
\begin{align}
\int_{x\in K|\xi^\perp}V_K(x,\xi)^q\, dx=&\int_{x\in K|\xi^\perp}V_K(x,\xi)^{q-1}\int_{w\in K(x,\xi)} dw\, dx \notag\\
=&\frac{1}{k}\int_{x\in K|\xi^\perp}V_K(x,\xi)^{q-1}\int_{y\in\partial K(x,\xi)}y\cdot \nu_{\xi}(y) \,d\tH^{k-1}(y)\, dx.   \label{2.2}
\end{align}

\begin{lem}\label{lem-nv}
	Let $\xi\in G(n,k)$ be  a subspace that contains a line-free direction $u$. Then
  the normal vector $\nu_{K}(y)$ of $K$ exists for $\tH^{k-1}$-a.e. $y\in \partial K\cap (\xi+x_1)$ and
$\tH^{n-k}$-a.e. $x_1\in \xi^\perp$.
Moreover, if we denote $\nu_\xi$ to be the  Gauss map of the $k$-dimensional convex body $K\cap (\xi + x_1)$, then
\begin{equation}
\nu_{\xi}(y)=\frac{P_\xi \nu_K(y)}{|P_\xi \nu_K(y)|}=\frac{\nu_K(y)-P_{\xi^\perp}\nu_K(y)}{|P_\xi \nu_K(y)|}, \label{nv3}
\end{equation}
for $\thh^{k-1}$-a.e $y\in \partial K\cap (\xi+x_1)$ and $\tH^{n-k}$-a.e. $x_1\in K|\xi^\perp$.
\end{lem}

\begin{proof}
For $x\in u^\perp$,   denote $x=(x_1,x_2)$ to be the point  $x_1+x_2$ so that
 $x_1\in \xi^\perp$ and $x_2\in \xi\cap u^\perp.$
As   in the Preliminaries, denote $O_{K_u}$ to be the set of points $x\in K_u$ at which
$g^+$ or $g^-$  is not differentiable. Since $\hn(O_{K_u}) = 0$,
it follows from the Fubini-Tonelli theorem that for  $\thh^{n-k}$-a.e. $x_1\in K|\xi^\perp$,
\begin{equation}
	\thh^{k-1} \left(O_{K_u}\cap (\xi + x_1) \right) = 0.
	\label{diff of Xk on slice}
\end{equation}
It follows from this and \eqref{normal-gf} that, for $\thh^{n-k}$-a.e. $x_1\in K|\xi^\perp$,
\[ \nu_K(y^+) =  \nu_K(T_+(x_1,x_2)) \quad {\rm and} \quad \nu_K(y^-) =\nu_K(T_-(x_1,x_2)) \]
exist for $\thh^{k-1}$-a.e. $x_2\in \xi\cap{u^\perp}$,   and consequently
$\nu_K(y)$  exists for $\thh^{k-1}$-a.e. $y\in \partial K \cap (\xi+x_1)$.

For the second assertion, recall that $\nabla_{x_2}$ is the gradient w.r.t $x_2$, that is,
the gradient in $\xi\cap u^\perp.$

First, at the points where $\nabla g^{\pm}(x_1,x_2)$ exist, $\nabla_{x_2} g^{\pm}$ must exist,
and hence, by \eqref{normal-gf} we have
\be\label{nv3+}  \nu_{\xi} (y^+) =  \frac{(-\nabla_{x_2}g^+(x_1,x_2),1) }{\sqrt{1+|\nabla_{x_2} g^+(x_1,x_2)|^2}},  \quad   \nu_\xi(y^-) = \frac{(\nabla_{x_2}g^-(x_1,x_2),-1) }{\sqrt{1+|\nabla_{x_2} g^-(x_1,x_2)|^2}}, \ee
and
\[ \nu_K(y^+) = \frac{(-\nabla g^+(x),1)}{\sqrt{1+|\nabla g^+(x)|^2}}  \quad {\rm and} \quad  \nu_K(y^-) = \frac{( \nabla g^-(x),-1)}{\sqrt{1+|\nabla g^-(x)|^2}}, \]
for   $\tH^{k-1}$-a.e. $x_2\in K_u\cap (\xi+x_1)$, and for   $\tH^{n-k}$-a.e. $x_1\in K|\xi^\perp$.

Since
\[ (-\nabla_{x_2}g^+(x_1,x_2),1) = P_{\xi} (-\nabla g^+(x_1,x_2),1), \quad  (\nabla_{x_2}g^-(x_1,x_2),-1) = P_{\xi} (\nabla g^-(x_1,x_2),-1),\]
we obtain
\be \label{modPv}
|P_\xi \nu_K(y^+)| = \frac{\sqrt{1+|\nabla_{x_2} g^+(x_1,x_2)|^2}}{\sqrt{1+|\nabla g^+(x_1,x_2)|^2}},
\quad |P_\xi \nu_K(y^-)| = \frac{\sqrt{1+|\nabla_{x_2} g^-(x_1,x_2)|^2}}{\sqrt{1+|\nabla g^-(x_1,x_2)|^2}},
\ee
and hence \eqref{nv3} follows.
\end{proof}

\begin{rem}	
One reason that we always use the graph functions to proceed the proof is the following.
	 Denote by $\tH^{n-k}\otimes\tH^{k-1}$ the product measure of the restrictions of $\tH^{n-k}$
and $\tH^{k-1}$ to $\xi^\perp$ and $\xi$, respectively. The problem is that, usually,
$\tH^{n-k}\otimes\tH^{k-1} \neq \hn$.
In fact, there are measurable $E,F$ with  $\tH^{n-k}(E),\tH^{k-1}(F)<\infty$ satisfying
		\begin{equation*}
			\tH^{n-k}\otimes\tH^{k-1}(E\times F) < \hn(E\times F).
		\end{equation*}
\end{rem}

The following lemma is required in both   this and the next sections.

\begin{lem}\label{measure transformation}
	Suppose \(F: \partial K\rightarrow\tr\) is integrable and $\xi\in G(n,k)$ contains
a line-free direction of $K$. Then, there holds
	\[ \int_{x_1\in K|\xi^\perp}\int_{y\in \partial K(x_1, \xi)}F(y) \,
d\tH^{k-1}(y)\, dx_1=\int_{y\in \partial K} F(y)|P_\xi \nu_K(y)| \, d\tH^{n-1}(y). \]
\end{lem}

\begin{proof}
	 Let $u\in \xi$ be a line-free direction of $K$.   Note that \(P_{u^\perp}(\partial K(x,\xi))=K_u\cap(x+\xi)\) and $K|\xi^\perp=K_u|\xi^\perp$. %, \(\tH^{n-k}(\partial (K|\xi^\perp))=0,\tH^{k-1}(\partial K(z,\xi))=0\)
Now we use all the the notations in the proof of Lemma \ref{lem-nv}. By \eqref{a-f1}, \eqref{modPv} and
\eqref{normal-kd}, we get
\begin{align*}
\int_{y\in \partial K} &F(y)|P_\xi \nu_K(y)| \, d\tH^{n-1}(y)\\
&= \int_{x\in K_u} F(y^+)|P_\xi \nu_K(y^+)| \sqrt{1+|\nabla g^+(x)|^2}\, dx \\
&\hspace{60pt} +\int_{x\in K_u} F(y^-)|P_\xi \nu_K(y^-)| \sqrt{1+|\nabla g^-(x)|^2}\, dx \\
&= \int_{x_1\in K|\xi^\perp}  \int_{x_2\in K_u \cap (\xi+x_1) }
      F(y^+)\sqrt{1+|\nabla_{x_2}g^+(x_1,x_2)|^2}\, dx_2\, dx_1    \\
&\hspace{60pt}
+\int_{x_1\in K|\xi^\perp}  \int_{x_2\in K_u \cap (\xi+x_1) } F(y^-)\sqrt{1+|\nabla_{x_2} g^-(x_1,x_2)|^2}\, dx_2\, dx_1\\
&=  \int_{x_1\in K|\xi^\perp} \int_{y\in \partial K\cap(\xi+x_1)} F(y ) \, d\tH^{k-1}(y)\, dx_1 \\
&=\int_{x_1\in K|\xi^\perp}\int_{y\in \partial K(x_1, \xi)}F(y) \, d\tH^{k-1}(y)\, dx_1.
	\end{align*}
\end{proof}

Plugging \eqref{nv3} into \eqref{2.2} and using Lemma \ref{measure transformation} and
\eqref{kXf}, we have
\begin{align}
&k\int_{x\in K|\xi^\perp} V_K(x,\xi)^q \, dx \notag \\
=&\int_{x\in K|\xi^\perp}V_K(x,\xi)^{q-1}
\int_{y\in \partial K(x,\xi)}y\cdot\frac{\nu_K(y)-P_{\xi^\perp}\nu_K(y)}{|P_\xi \nu_K(y)|} \,
d\tH^{k-1}(y)\, dx \notag \\
=&\int_{y\in\partial K} V_K(y, \xi)^{q-1}y\cdot \nu_K(y) \, d\tH^{n-1}(y)-\int_{y\in \partial K}V_K(y, \xi)^{q-1}y\cdot P_{\xi^\perp}\nu_K(y) \, d\tH^{n-1}(y).  \label{2.3}
\end{align}

\vskip 10pt

\begin{lem}\label{lem-dv-p2}
If $\xi\in G(n,k)$ contains a line-free direction $u\in \sn$,
then
	\begin{equation}\label{2.4}
		\int_{y\in\partial K}V_K(y, \xi)^{q-1} y \cdot P_{\xi^\perp}\nu_K(y)\, d\hn(y)
=-\frac{1}{q}\int_{z\in K|\xi^\perp} z\cdot\nabla\left(V_K(z, \xi)^q\right) \, dz.
	\end{equation}
Here,  $\nabla V_K(\cdot, \xi)$ means the gradient in $\rn$, but it is also equivalent to the gradient in $\xi^\perp$.
\end{lem}

\begin{proof}
Observe that the definition of  $X$-ray function of $K$ is equivalent to
	\begin{equation}
            X_{K}(x,u):=\left\{ \begin{matrix}
			g^+(x)-g^-(x)&\quad x\in K_u\\
			0&\quad x\notin K_u
		\end{matrix} \right.  \label{Def chord func}
        \end{equation}
Then the gradient about $x$ is
\begin{equation}\label{c-g}
\nabla X_{K}(x,u) = \nabla g^+(x)-\nabla g^-(x),
\end{equation}
for \(\tH^{n-1}\)-a.e. \(x\in  {K_u}\), and is equal to $0$ outside $K_u$.

 As usual, we use the notation $x=(x_1,x_2)$ with $x_1\in \xi^\perp $ and $x_2\in \xi\cap u^\perp$.
Then
\[		
V_K(x_1, \xi)=\int_{x_2\in u^\perp\cap (\xi+x_1)}X_{K}(x_2,u)\, dx_2
=\int_{x_2\in u^\perp\cap\xi}X_{K}((x_1,x_2),u)\, dx_2.	\]

Similar to the proof of Lemma \ref{lem-nv},
$\nabla_{x_1} X_{K}((x_1,x_2),u)$ exists   for $\tH^{n-k}$-a.e. \(x_1\in K|\xi^\perp\) and for \(\tH^{k-1}\)-a.e. $x_2\in u^\perp\cap\xi$. Using essentially the Lebesgue differentiation theorem {(for the smoothness of the main line, we move the usage to Appendix \ref{appendix:LDT})},
we get that
	\begin{equation}\label{g1}
		\nabla V_K(x_1, \xi)=\int_{x_2\in u^\perp\cap\xi} \nabla_{x_1} X_{K}((x_1,x_2),u)\, dx_2 \quad
\text{for }\tH^{n-k}\text{-a.e. }x_1\in K|\xi^\perp.
	\end{equation}
Note that \(\nabla_{x_1}f= P_{\xi^\perp} (\nabla f)\) holds whenever \(\nabla f\) exists.

One can see that, in the proof of Lemma \ref{lem-nv},
\begin{equation}\label{pv1}
P_{\xi^\perp} \nu_K(y^+) = -\frac{\nabla_{x_1} g^+(x)}{(1+|\nabla g^+(x)|^2)^\frac12}, \ \ \
P_{\xi^\perp} \nu_K(y^-) = \frac{\nabla_{x_1} g^-(x)}{(1+|\nabla g^-(x)|^2)^\frac12}
\end{equation}
and clearly, $P_{\xi^\perp} y^\pm = x_1$.
Then,
by \eqref{g1}, \eqref{c-g}, \eqref{pv1},  and the area formula \eqref{a-f1}, we obtain
\begin{align*}
\frac{1}{q}&\int_{z\in K|\xi^\perp} z\cdot\nabla\left(V_K(z, \xi)^q\right) \, dz\\
&=\int_{x_1\in K|\xi^\perp} V_K(x_1, \xi)^{q-1}x_1\cdot \nabla V_K(x_1, \xi) \, dx_1\\
&=\int_{x_1\in K_u|\xi^\perp}\int_{x_2\in u^\perp\cap\xi}V_K(x_1, \xi)^{q-1}x_1\cdot
   \nabla_{x_1} X_{K}((x_1,x_2),u)\, dx_2\, dx_1\\
&=\int_{x\in K_u}V_K(x,\xi)^{q-1} x_1 \cdot(\nabla_{x_1} g^+(x)-\nabla_{x_1} g^-(x))\, dx\\
&=-\int_{x\in K_u}V_K(x,\xi)^{q-1} y^+\cdot P_{\xi^\perp} \nu_K(y^+)(1+|\nabla g^+(x)|^2)^\frac12 \, dx \\
  &\ \ \ \ \ \ \ -\int_{x\in K_u}V_K(x,\xi)^{q-1} y^-\cdot P_{\xi^\perp} \nu_K(y^-)(1+|\nabla g^-(x)|^2)^\frac12 \, dx\\
&=-\int_{y\in \partial K}V_K(y, \xi)^{q-1} y\cdot P_{\xi^\perp} \nu_K(y)d\hn(y).
	\end{align*}
This gives \eqref{2.4}.
\end{proof}

The following lemma will be used in dealing with singularities. Note that the gradient $\nabla F$ of a concave function $F$
may blow-up on the boundary of its domain, and hence the lemma requires a proof under appropriate assumptions.

\begin{lem}\label{Integration by parts for concave functions}
	Let \(s>0\) and $\Omega$ a convex body in \(\tr^k\). If $F : \Omega \rightarrow [0,\infty)$ is concave and   vanishes on   $\partial \Omega$, then
	\begin{equation}
		\int_\Omega x\cdot \nabla(F(x)^s)dx=-k\int_\Omega F(x)^sdx.
	\end{equation}
\end{lem}

\begin{proof}
Write $x=(x_1,...,x_k)$.
It suffices to prove that
\[
\int_{\Omega} x_i  \partial_{x_i} (F(x)^s)\, dx = -\int_{\Omega} F(x)^s\, dx.
\]
Or equivalently,
\[ \int_{\Omega} \partial_{x_i} (x_i F(x)^s)\, dx = 0.\]
By using  Fubini's theorem, it suffices to show that
\[\int_{a}^b  \frac d{dt}\left (tf(t)^s\right) dt = 0,  \]
for any concave function $f: [a,b] \to [0,\infty)$ satisfying $f(a) = f(b) = 0.$

In fact, for any $\varepsilon>0$, $t\mapsto tf(t)^s$ is Lipschitz on
$[a+\varepsilon,b-\varepsilon]$, and hence
\[
\int_{a+\varepsilon}^{b-\varepsilon}  \frac d{dt}\left (tf(t)^s\right) dt
= (b-\varepsilon)f(b-\varepsilon)^s- (a+\varepsilon)f(a+\varepsilon)^s.
\]
The remaining part is to take limits, and we explain as follows.
Since   $f$ is continuous,   we can directly take the limit $\varepsilon\rightarrow 0^+$
on the right-hand side. For the left-hand side, note that since $f$ is concave and $f(a)=f(b)$,
there exists some $c\in (a,b)$  such that the derivative $f'$ is  nonnegative on $[a,c]$
and nonpositive on $[c,b]$.
 Therefore, by  the monotone convergence theorem, the limit $\varepsilon\rightarrow 0^+$
 can also be taken on the left-hand side.
\end{proof}

Now we are able to complete  the
\begin{proof}[\bf Proof of Theorem \ref{div-local}]
Since $u\subset \sn \cap \xi$ is a line-free direction of $K$,   the function
$V_K(\cdot, \xi)^{\frac{1}{k}}$ vanishes on $\partial (K|\xi^\perp)$.
By the Brunn-Minkowski inequality (or Brunn's concavity principle),  the function
\[
\xi^\perp\ni z\longmapsto V_K(z, \xi)^{\frac{1}{k}}\text{ is concave on   }K|\xi^\perp.
\]
Consequently, applying Lemma \ref{Integration by parts for concave functions}  yields that
	\[
	\int_{z\in K|\xi^\perp} z\cdot \nabla(V_K(z, \xi)^q) \, dz
=-(n-k)\int_{z\in K|\xi^\perp} V_K(z, \xi)^q \, dz.
	\]
This, together with \eqref{2.4}, gives that
	\begin{equation}
		\label{2.6}
		\int_{y\in \partial K}V_K(y, \xi)^{q-1} y\cdot P_{\xi^\perp}\nu_K(y)\, d\hn(y)
=\frac{n-k}{q}\int_{z\in K|\xi^\perp} V_K(z, \xi)^q \, dz.
	\end{equation}
Recall  the equation \eqref{2.3},
\begin{align*}
k&\int_{z\in K|\xi^\perp}V_K(z, \xi)^q \, dz \\
 &=\int_{y\in \partial K}V_K(y, \xi)^{q-1}y\cdot \nu_K(y) \, d\tH^{n-1}(y)
    -\int_{y\in \partial K}V_K(y, \xi)^{q-1} y\cdot P_{\xi^\perp}\nu_K(y) \, d\tH^{n-1}(y).
\end{align*}
Therefore,		
\[
\int_{z\in K|\xi^\perp}V_K(z, \xi)^q \, dz
  =\frac{q}{n-k+kq}\int_{y\in \partial K}V_K(y, \xi)^{q-1} y\cdot \nu_K(y) \, d\hn(y).
\]
\end{proof}

\begin{thm}\label{divergence-type formula theorem}
	Let \(K\in \tk^n\), \(q>0\) and \(0<k<n\). Then
	\begin{align}\label{divergence-type formula}
\int_{\xi\in G(n,k)}\int_{z\in K|\xi^\perp} &V_K(z, \xi)^q \, dz\,  d\nu_k(\xi) \nonumber\\
&=\frac{q}{n-k+kq}\int_{\xi\in G(n,k)}\int_{y\in \partial K}V_K(y, \xi)^{q-1}y\cdot \nu_K(y) \, d\hn(y)d\nu_k(\xi).
	\end{align}
\end{thm}
\begin{proof}
	By Lemma \ref{freesec} and Theorem \ref{div-local}, for $\nu_k$-a.e. \(\xi\in G(n,k)\),
\[
\int_{z\in K|\xi^\perp}V_K(z, \xi)^q \, dz
=\frac{q}{n-k+kq}\int_{y\in \partial K}V_K(y, \xi)^{q-1}y\cdot \nu_K(y) \, d\hn(y).
\]
 Theorem \ref{divergence-type formula theorem} now follows.
\end{proof}

Making change of variables, we immediately have the following corollary.
\begin{cor}
Let $K\in\mathcal{K}^n$ and $q>0$. Then   the intersection measure \(F_{k,q}(K,\cdot)\) is finite and
	\begin{equation}
		W_{k,q}(K)=\frac{1}{n-k+kq}\int_{S^{n-1}}h_K(v) \, dF_{k,q}(K,v).
	\end{equation}
	If \(K\)   contains the origin, then
	\begin{equation}\label{fq-fcmeasure}
		W_{k,q}(K)=G_{k,q}(K,S^{n-1}).\notag
	\end{equation}
\end{cor}

By the Fubini-Tonelli theorem and the identity $V_K(z, \xi) = V_K(z+x, \xi), \forall x\in \xi$,
we can  rewrite \eqref{divergence-type formula}  as
\begin{align*}
\int_{z\in K}\int_{\xi\in G(n,k)} &V_K(z, \xi)^{q-1} \, d\nu_k(\xi) dz \\
&=\frac{q}{n-k+kq}\int_{y\in \partial K} \Big( \int_{\xi\in G(n,k)}V_K(y, \xi)^{q-1} \,
d\nu_k(\xi)\Big) \, y\cdot \nu_K(y)\, d\hn(y).
\end{align*}
This explains why we call \eqref{divergence-type formula}  a divergence type formula.

\section{The Differential Formula of Intersection Integral}

The purpose of this section is to prove the following differential formula of intersection integral
and intersection measure.

\begin{thm} \label{mainthm1}
	Let \(K\in\mathcal{K}^n\), $f\in C(\sn)$, and
$K_t$ be the Wulff shape
		\begin{equation}\label{wlf5}
K_t=\{ x\in\rn:x\cdot v\leq h_t(v) \text{ for all }v\in S^{n-1}\},
		\end{equation}
with $h_t = h_K + tf$, $|t|<\delta$.
Then, for $k=0,1, \ldots, n-1$ and $q>0$,
	\begin{equation}
		\frac{d}{dt}\Big|_{t=0}W_{k,q}(K_t)=\int_{S^{n-1}}f(v) \, dF_{k,q}(K,v).
	\end{equation}
\end{thm}

The following lemma is adapted from \cite[Lemma 5.2]{LXYZ2020} and \cite{HLYZ}.
While it was not stated explicitly in this form, the conclusion was essentially contained in their proofs.
For completeness, we provide a proof here.
Recall the notation $O_{K_u}$ introduced in the Preliminaries, which denotes the set of points
where the graph functions are not differentiable.

\begin{lem} \cite[Lemma 5.2]{LXYZ2020} \cite{HLYZ} \label{E1.1}
	Suppose $K\in\kn$ and
	$K_t$ is the Wulff shape defined by \eqref{wlf5}. Let $u\in\sn$, $x\in K_u$, and let $y$ and $y^-$
be the upper and lower points of $\partial K \cap (x+\mathbb Ru)$.
	Then, for the points $x\in K_u\setminus O_{K_u}$, which means $y^+, y^- \in \partial K\setminus  \sigma_K$, there holds
	\begin{equation}\label{v8}
		\frac{dX_{K_t}(x, u)}{dt}\Big|_{t=0}
		= \frac{f(\nu_K(y^+))}{u\cdot \nu_K(y^+)} - \frac{f(\nu_K(y^-))}{u\cdot \nu_K(y^-)}.
	\end{equation}
Moreover,	such points $x$ occur $\hn$-a.e. in $K_u$.
\end{lem}

\begin{proof}
For simplicity, denote $  g_t^+ =  g_{K_t}^+$, and  $ g_t^- =  g_{K_t}^-$.
Since $X_{K_t}(x,u) =  g^+_t(x) - g^-_t(x),$ it suffices to prove
\begin{equation}\label{5.0}
\frac{dg^+_t(x)}{dt}\Big|_{t=0^+}
		= \frac{f(\nu_K(y^+))}{u\cdot \nu_K(y^+)}, \quad \forall x\in K_u\setminus O_{K_u}.
\end{equation}
	Then, similarly,
	\[\frac{dg^+_t(x)}{dt}\Big|_{t=0^-}
		= \frac{f(\nu_K(y^+))}{u\cdot \nu_K(y^+)}, \quad \forall x\in K_u\setminus O_{K_u},\]
		and
	\[\frac{dg^-_t(x)}{dt}\Big|_{t=0^+}=\frac{dg^-_t(x)}{dt}\Big|_{t=0^-}
		= \frac{f(\nu_K(y^-))}{u\cdot \nu_K(y^-)}, \quad \forall x\in K_u\setminus O_{K_u},\]

For convenience, extend $f$ and $h_t$ to be positive $1$-homogeneous functions on $\rn$.
Note that, for all $x\in K_u$,
\[-  g_t^+(x) = \sup \{  x\cdot z - h_t(z,1) : z\in u^\perp \}.\]
Let $x_0\in K_u\setminus O_{K_u}$, and let $z_0= -\nabla g_0^+(x_0)$. Then, on one hand,
$(z_0,1)/|(z_0,1)|$ is the unique outer unit normal of $K$ at $(x_0,g^+_0(x_0))$, and
\[
-  g_0^+(x_0) =  x_0\cdot z_0 - h_0(z_0,1),
\]
and
\begin{equation}\label{5.1}
\frac{-  g_t^+(x_0)  +  g_0^+(x_0)}t \ge \frac{ - tf(z_0,1) }{t} = -f(z_0,1).
\end{equation}
On the other hand, let  $(z_t,1)$ be an outer normal of $K_t$ at $(x_0,g^+_t(x_0))$. Then,
\begin{equation}\label{5.2}
-g_t^+(x_0) =  x_0\cdot z_t - h_t(z_t,1).
\end{equation}
We have
\begin{equation}\label{5.3}
x_0\cdot z_t + g_0^+(x_0) = (x_0, g_0^+(x_0))\cdot (z_t, 1) \le h_0(z_t, 1).
\end{equation}
By \eqref{5.2} and \eqref{5.3},
\begin{align}
 - g_t^+(x_0) + g_0^+(x_0) &= x_0\cdot z_t - h_t(z_t, 1) + g_0^+(x_0) \nonumber\\
  &\le h_0(z_t, 1) - h_t(z_t, 1) \nonumber\\
  &=-t f(z_t, 1).  \label{5.4}
\end{align}

Since
 $(z_0,1)/|(z_0,1)|$ is the unique outer normal of $K$ at $(x_0,g^+_0(x_0))$, it is well-known that
 $(z_t,1)/|(z_t,1)|$ will converge to $(z_0,1)/|(z_0,1)|$ as $t\to 0$, and hence $z_t\to z_0$ as well.
 Since $f$ is continuous, by \eqref{5.1} and \eqref{5.4}, it follows that
    \begin{equation}\label{5.5}
\frac{dg^+_t(x)}{dt}\Big|_{t=0^+}= \lim_{t\to0^+}\frac{-  g_t^+(x_0)  +  g_0^+(x_0)}t  = - f(z_0,1).
    \end{equation}
Since $f(z_0,1)$ is the positive $1$-homogeneous extension, we have
\[
z_0= - \nabla g^+(x_0), \ \ \
\nu_K(y_0^+)=(z_0,1)/|(z_0,1)|,
\]
and
    \[  f(\nu_K(y_0^+)) =  \frac{f(z_0,1)}{|(z_0,1)|} =  \frac{f(z_0,1)}{\sqrt{1+|\nabla g^+(x_0)|^2} }
    = f(z_0,1)\cdot (u\cdot \nu_K(y_0^+)).\]
    This and \eqref{5.5} give \eqref{5.0} and hence \eqref{v8}.
\end{proof}

Using the above tool,  we first differentiate the inner integral of $W_{k,q}(K_t)$.
We shall need the following generalized dominated convergence theorem and its corollary
for a product measure space.

\vskip 5pt

\noindent{\bf Generalized dominated convergence.}
Suppose $f_k, \phi_k, f, \phi$ are integrable functions in a measure space $(X,\mu)$ with $f_k\rightarrow f$,
$\phi_k\rightarrow \phi$, and $|f_k|\leq \phi_k$ pointwise almost everywhere.
If $\int_X \phi_k d\mu \to \int_X\phi d\mu $, then $\int_X f_kd\mu \to  \int_X fd\mu$.
\vskip 5pt

The following corollary of the generalized dominated convergence theorem is required.
\begin{lem}
	\label{exchange lim and inner integral}
	Let $(X, \mu)$ and $(Y, \nu)$ be two measure spaces. Suppose
	\(f,f_k,\phi,\phi_k\in L^1(X\times Y)\), \(k\in\tn^+\), such that \(f_k\rightarrow f\), \(\phi_k\rightarrow\phi\) for $\mu\otimes\nu$-a.e. \((x,y)\in X\times Y\), and \(|f_k|\leq \phi_k\) for each $k$.
Suppose
\[\lim_{k\rightarrow\infty}\int_Y\int_X \phi_k(x,y)dxdy=\int_Y\int_X \phi(x,y)dxdy.\]
Then there exists a subsequence $f_{i_k}$ such that,
for $\nu$-a.e. \(y\in Y\), $\lim_{k\rightarrow\infty}\int_X f_{i_k}(x,y)dx$ exists and
	\begin{equation}
		\lim_{k\rightarrow\infty}\int_X f_{i_k}(x,y)dx=\int_X f(x,y)dx. \label{exchange lim and inner integral formula}
	\end{equation}
\end{lem}
	
\begin{proof} By the assumption and   the generalized dominated convergence theorem, we have
\[ \|f_k-f\|_{L^1(X\times Y)}\longrightarrow 0. \]
Thus, there exists a subsequence $ (f_{i_k})_{k\ge1}$ such that
\[ \| f_{i_k} - f\|_{L^1(X\times Y)}\le 2^{-k}.    \]
It follows from the monotone convergence theorem that
\[
\int_Y \left( \sum_{k=1}^\infty \int_X |f_{i_k}(x,y)-f(x,y)| \,  dx\right)dy
= \sum_{k=1}^{\infty}\|f_{i_k}-f\|_{L^1(X\times Y)} \le 1. \]
Then  for $\nu$-a.e. $y\in Y$,
\[ \sum_{k=1}^\infty \int_X |f_{i_k}(x,y)-f(x,y)| \,  dx < \infty,\]
and hence
\[
\lim_{k\to\infty}
\int_X|f_{i_k}(x,y)-f(x,y)|\,dx=0.
\]
This implies  \eqref{exchange lim and inner integral formula}.
\end{proof}

\begin{lem}\label{varation of section volume-th}
	For $\nu_k$-a.e. $\xi\in G(n,k)$, and for $\tH^{n-k}$-a.e. $z\in \xi^\perp$,
	\begin{equation}
		\frac{d}{dt}\Big|_{t=0} V_{K_t}(z, \xi) =\int_{\partial K(z, \xi)}\frac{f(\nu_K(y))}{|P_\xi\nu_K(y)|}d\tH^{k-1}(y). \label{varation of section volume}
	\end{equation}
\end{lem}
\begin{proof}
	Let $\xi\in G(n,k)$ be a $k$-dimensional subspace that contains a line-free
	direction $u\in\sn$. Lemma \ref{freesec} suggests that such $\xi$ is $\nu_k$-a.e.
Now, by	Lemma \ref{E1.1} and \eqref{nv3+}, for  $\tH^{n-k}$-a.e. $x_1\in K|\xi^\perp$,
	\begin{equation}\label{variation of chord}
		\frac{X_{K_t}((x_1,x_2),u)-X_K((x_1,x_2),u)}{t}\longrightarrow \frac{f(\nu_K(y^+))}{u\cdot\nu_K(y^+)}-\frac{f(\nu_K(y^-))}{u\cdot\nu_K(y^-)}\quad\text{ as }t\rightarrow 0,
	\end{equation}
	where \(y^+,y^-\) are the upper and lower points of $\partial K\cap(x+\tr u)$. Here,
we view  \(u^\perp\) as the product space of $\xi^\perp\times(\xi\cap u^\perp)$, and $x=(x_1,x_2).$
	
Without loss of generality, assume that the origin is in the interior of $K$; otherwise, one can replace $K$ by $K-x_0$
where $x_0$ is an interior point, and then proceed the proof. Then, $\exists c>0$, such that for sufficiently small $t$,
\[(1-c|t|)K\subset  K_t \subset (1+c|t|)K.\]
Denote $\phi_t: u^\perp = \xi^\perp \times \xi\cap u^\perp   \to \tr $ to be the family of dominated functions given by
\[
\phi_t(x_1,x_2) = \frac{1}{|t|}\Big( X_{(1+c|t|)K}((x_1,x_2),u)- X_{(1-c|t|)K}((x_1,x_2),u)\Big).
\]
Denote
\[f_t(x_1,x_2) = \left|\frac{1}{t}\Big(X_{K_t}((x_1,x_2),u)-X_{K}((x_1,x_2),u)\Big)\right|. \]
Then
\[
f_t(x_1,x_2) \le \phi_t(x_1,x_2).
\]
Note that the total mass of $X_{(1\pm c|t|)K}(x,u)$ on $u^\perp$ is exactly $V((1\pm c|t|)K)$.
\[
\lim_{t\rightarrow0}\int_{\xi^\perp}\int_{u^\perp\cap\xi}\phi_t(x_1,x_2) dx_2dx_1
= \lim_{t\to 0} \frac1{|t|} ((1+c|t|)^n - (1-c|t|)^n) V(K) = 2nc V(K).
\]

By Lemma \ref{E1.1}, we have
\begin{align*}
\int_{\xi^\perp}\int_{u^\perp\cap\xi}\lim_{t\rightarrow0}\phi_t(x_1,x_2) dx_2dx_1
&=2c \int_{\xi^\perp}\int_{u^\perp\cap\xi}
\Big(\frac{h_K(\nu_K(y^+))}{u\cdot \nu_K(y^+)} - \frac{h_K(\nu_K(y^-))}{u\cdot \nu_K(y^-)}\Big) dx_2 dx_1\\
&=2c \int_{\partial K} h_K(\nu_K(y)) d\hn(y)\\
&=2cnV(K).
\end{align*}
Thus,
\begin{align*}
		\lim_{t\rightarrow0}\int_{\xi^\perp}\int_{u^\perp\cap\xi}\phi_t(x_1,x_2) dx_2dx_1
		=\int_{\xi^\perp}\int_{u^\perp\cap\xi}\lim_{t\rightarrow0}\phi_t(x_1,x_2) dx_2dx_1.
\end{align*}

	Now, let $(t_k)_{k\ge 1}$ be an arbitrary sequence of positive numbers that converges to $0$. By Lemma \ref{exchange lim and inner integral},   each subsequence of $(f_{t_k})_{k\ge 1}$ has a convergent subsubsequence  $(f_{t_{i_k}})_{k\ge 1}$, such that 	for $\tH^{n-k}$-a.e. $x_1 \in \xi^\perp$
\begin{align*}
\lim_{k\to \infty} \int_{u^\perp\cap\xi} f_{t_{i_k}}(x_1,x_2) dx_2 =\int_{u^\perp\cap\xi}\lim_{k\to \infty} f_{t_{i_k}}(x_1,x_2)  dx_2.
\end{align*}
	By this,   \eqref{variation of chord}, \eqref{nv3}, and the area formula \eqref{normal-kd}, we obtain that
for $\tH^{n-k}$-a.e. $z=x_1\in \xi^\perp$,
	\begin{align*}
		 \lim_{k\to \infty} \frac{ V_{K_{t_{i_k}}}(x_1, \xi)-V_{K}(x_1, \xi)}{t_{i_k}}
=& \lim_{k\to \infty} \frac{1}{{t_{i_k}}}\int_{u^\perp\cap\xi}\Big( X_{K_{t_{i_k}}}((x_1,x_2),u)-X_{K}((x_1,x_2),u) \Big)dx_2\\
=& \lim_{k\to \infty} \int_{u^\perp\cap\xi} f_{t_{i_k}}(x_1,x_2) dx_2 \\
=&\int_{u^\perp\cap\xi}\lim_{k\to \infty} f_{t_{i_k}}(x_1,x_2)  dx_2.\\
=&\int_{K(x_1,\xi)|u^\perp}\Big(\frac{f(\nu_K(y^+))}{u\cdot\nu_K(y^+)}-\frac{f(\nu_K(y^-))}{u\cdot\nu_K(y^-)}\Big)dx_2\\
=&\int_{\partial K(x_1,\xi)}\frac{f(\nu_K(y))}{|P_\xi\nu_K(y)|}d\tH^{k-1}(y).
	\end{align*}
Since we have proved that each subsequence of $(t_k)_{k\ge1}$ has  subsubsequence  such that the above convergence holds, we have
\[\lim_{k\to \infty} \frac{ V_{K_{t_{k}}}(x_1, \xi)-V_{K}(x_1, \xi)}{t_{k}} =\int_{\partial K(x_1,\xi)}\frac{f(\nu_K(y))}{|P_\xi\nu_K(y)|}d\tH^{k-1}(y).\]
Since $(t_k)_{k\ge1}$ is arbitrary, we complete the proof of this lemma.
\end{proof}

\begin{lem}\label{dominated convergence}
	Let \(K\in\mathcal{K}^n\) and $q > 0, 0<k<n$. There is a class of nonnegative integrable functions
$F_t(z,\xi)$ defined for $\xi \in G(n,k)$ and $z \in \xi^\perp$, such that	
	\[
	\left|\frac{1}{t}\Big(V_{K_t}(z,\xi)^q-V_{K}(z,\xi)^q\Big)\right|\leq F_t(z,\xi).
	\]
	Moreover, the limit function $\lim_{t\rightarrow 0} F_t(z,\xi)$ exists and is integrable. It satisfies
	\begin{equation}\label{dominated functions' convergence}
		\lim_{t\rightarrow0}\int_{G(n,k)}\int_{\xi^\perp}F_t(z,\xi)dzd\nu_k(\xi) = \int_{G(n,k)}\int_{\xi^\perp}\lim_{t\rightarrow0}F_t(z,\xi)dzd\nu_k(\xi).
	\end{equation}
\end{lem}
\begin{proof}
	Without loss of generality, we assume that the origin is in the interior of $K$.
Since $f$ is continuous  on $S^{n-1}$,
we can choose constants \(c,\delta>0\) s.t. 	
	\[(1-c|t|)K\subset K_t\subset (1+c|t|)K, \qquad\text{ for all} ~t\in(-\delta,\delta).\]
	Define
	\[
	 F_t(z,\xi):=\frac{1}{|t|}\Big(V_{(1+c|t|)K}(z,\xi)^q-V_{(1-c|t|)K}(z,\xi)^q\Big)
\geq\left|\frac{1}{t}\Big(V_{K_t}(z,\xi)^q-V_{K}(z,\xi)^q\Big)\right|.
	\]
	We will prove \eqref{dominated functions' convergence} by computing each side respectively,
and the integrability of $F_t$ will follow in this process.

	For the left-hand-side of \eqref{dominated functions' convergence},
make the changes of variables $z = (1+c|t|)z_1$, $z = (1-c|t|)z_2$,
and use the elementary property that $V_{\lambda K}(\lambda z,\xi)=\lambda^{k}V_K(z,\xi)$. Then, we get
	\begin{align*}
		 \int_{\xi^\perp}F_t(z,\xi)dz
=&\frac{1}{|t|}\Big(\int_{\xi^\perp}V_{(1+c|t|)K}(z,\xi)^qdz-\int_{\xi^\perp}V_{(1-c|t|)K}(z,\xi)^qdz\Big)\\
		 =&\frac{1}{|t|}\Big((1+c|t|)^{n-k+kq}\int_{\xi^\perp}V_{K}(z_1,\xi)^qdz_1-(1-c|t|)^{n-k+kq}
\int_{\xi^\perp}V_{K}(z_2,\xi)^qdz_2\Big).
	\end{align*}
	Therefore
	\begin{align*}
		 \lim_{t\rightarrow0}\int_{G(n,k)}\int_{\xi^\perp}F_t(z,\xi)dzd\nu_k(\xi)=
&\lim_{t\rightarrow0}\frac{(1+c|t|)^{n-k+kq}-(1-c|t|)^{n-k+kq}}{|t|}W_{k,q}(K)\\
		=&2c(n-k+kq)W_{k,q}(K).
	\end{align*}
	To handle the right hand side, by \eqref{varation of section volume},
Lemma \ref{measure transformation} and Theorem \ref{divergence-type formula theorem}, we have
\begin{align*}
\int_{G(n,k)}\int_{\xi^\perp}\lim_{t\rightarrow0} &F_t(z,\xi)dzd\nu_k(\xi)\\
=&\int_{G(n,k)}\int_{\xi^\perp}\lim_{t\rightarrow0}\frac{1}{|t|}
             \Big(V_{(1+c|t|)K}(z,\xi)^q-V_{(1-c|t|)K}(z,\xi)^q\Big)\, dz\, d\nu_k(\xi)\\
		=&\int_{G(n,k)}\int_{K|\xi^\perp}2cqV_{K}(z,\xi)^{q-1}\int_{\partial K(z,\xi)}
             \frac{h_K(\nu_K(y))}{|P_\xi\nu_K(y)|}\, d\tH^{k-1}(y)\, dz\, d\nu_k(\xi)\\
		=&2cq\int_{G(n,k)}\int_{\partial K}V_{K}(y,\xi)^{q-1}h_K(\nu_{K}(y))\, d\hn(y) \, d\nu_k(\xi)\\
		=&2c(n-k+kq)W_{k,q}(K).
	\end{align*}
The formula \eqref{dominated functions' convergence} holds.
\end{proof}

Now we are ready to prove our main theorem of this section.

\begin{proof}[Proof of Theorem \ref{mainthm1}]
By the generalized dominated convergence theorem, Lemma \ref{dominated convergence},
Lemma \ref{varation of section volume-th}, Lemma \ref{measure transformation}, and \eqref{3.1}, we obtain	
	\begin{align*}
		 \frac{d}{dt}\Big|_{t=0}W_{k,q}(K_t)=&\lim_{t\rightarrow0}\frac{1}{t}\Big(W_{k,q}(K_t)-W_{k,q}(K)\Big)\\
		 =&\int_{G(n,k)}\int_{K|\xi^\perp}\lim_{t\rightarrow0}\frac{V_{K_t}(z,\xi)^q-V_{K}(z,\xi)^q}{t}dzd\nu_k(\xi)\\
		=&q\int_{G(n,k)}\int_{K|\xi^\perp}V_{K}(z,\xi)^{q-1}\int_{\partial K(x,\xi)}\frac{f(\nu_K(y))}{|P_\xi\nu_K(y)|}d\tH^{k-1}(y)dxd\nu_k(\xi)\\
		=&q\int_{G(n,k)}\int_{\partial K}V_{K}(y,\xi)^{q-1}f(\nu_K(y))d\hn(y)d\nu_k(\xi)\\
		=&\int_{S^{n-1}}f(v)dF_{k,q}(K,v).
	\end{align*}
\end{proof}

\section{The Minkowski Problem for an Intersection Measure}

Minkowski problems for
various geometric measures have been extensively studied, see for example, \cite{L93jdg,BLYZ13jams,HLYZ,Zhao17jdg,LXYZ2020}.
For the classical Minkowski problem and the related Monge--Amp\`ere theory, see, for example, \cite{Nirenberg,Pogor,Caff89,Caff,Caff90loc}.
In this section, we solve the intersection Minkowski problem for an intersection measure stated in the introduction by a variational method.
First, we show the
necessary condition for an intersection measure.

\begin{lem}\label{necessity of Minkowski}
	Let \(K\in\tk^n\) and \(q>0 \). Then, the $k$-fractional area measure \(F_{k,q}(K,\cdot)\)
must not be concentrated on any hemisphere of $\sn$, and moreover it satisfies
	\begin{equation}
		\int_{\sn}v dF_{k,q}(K,v)=0.
	\end{equation}
\end{lem}
\begin{proof}
	Noting that $K$ has nonempty interior, we get that \(\widetilde{M}_{k,q}(K,\cdot)>0\)
on $\partial K$, and this implies that the surface area measure $S(K,\cdot)$ is absolutely
continuous with respect to \(F_{k,q}(K,\cdot)\). Thus, \(F_{k,q}(K,\cdot)\) cannot
be concentrated on any hemisphere.
	
 Let  \(x_0\in\rn\). By Theorem \ref{mainthm1} and the translation invariance  of  \(F_{k,q}(K,\cdot)\)
 and $W_{k,q}(\cdot)$, we have
	\begin{align*}
		\int_{\sn}x_0\cdot v dF_{k,q}(K,v)=&\int_{\sn}\left(h_K(v)+x_0\cdot v-h_K(v)\right) dF_{k,q}(K,v)\\
		=&\int_{\sn}h_{K+x_0}(v)dF_{k,q}(K+x_0,v)-\int_{\sn}h_K(v) dF_{k,q}(K,v)\\
		=&(n-k+kq)W_{k,q}(K+x_0)-(n-k+kq)W_{k,q}(K)\\=&0.
	\end{align*}
	As \(x_0\in\rn\) is arbitrary, we get
	\(\int_{\sn}v dF_{k,q}(K,v)=0.\)
\end{proof}

Then we consider a maximization problem that is associated with the intersection Minkowski problem.

For a non-zero finite Borel measure $\mu$ on $S^{n-1}$ and a positive continuous function $f \in C (S^{n-1})$, let
\[
\|f:\mu\|=\int_{S^{n-1}}f(u)d\mu(u).
\]
Define the functional $\Phi_{k,q,\mu}:\mathcal{K}^n\rightarrow\tr$, by
\[
\Phi_{k,q,\mu}(K)=\frac{W_{k,q}(K)^{\frac{1}{n-k+kq}}}{\|h_K:\mu\|}.
\]

\begin{lem}\label{trans optimization problem}
	Suppose \(q>0 \) and $\mu$ is a nonzero finite Borel measure on $\sn$. If the maximization problem
	\[\sup\{\Phi_{k,q,\mu}(K):K\in\mathcal{K}^n\}\]
	has a solution in \(\kno\), then there exists a \(K \in \kno\) s.t.
	\[F_{k,q}(K,\cdot)=\mu.\]
\end{lem}

\begin{proof}
	Suppose \(K_0\in\kno\) is a solution of the maximization problem.
	 Let \(f\in C(\sn)\) be an arbitrary continuous function. Let \(h_t=h_{K_0}+tf\), and denote by \(K_t\)
the Wulff shape $\blb h_t \brb$ generated by \(h_t\), where  $t\in(-\varepsilon,\varepsilon)$ and
the $\varepsilon$ here is small enough so that $h_t>0$ because $h_{K_0}>0$. Thus, $K_t\in\kno$.

By the assumption, the functional
\(t\mapsto\Phi_{k,q,\mu}(K_t)\) attains its maximum at \(t=0\). Note that \(\Phi_{k,q,\mu}(K_t)\)
may not be differentiable at \(t=0\). Thus we consider
	\[
\phi(t) :=W_{k,q}(K_t)^{\frac{1}{n-k+kq}}/\|h_t:\mu\| \qquad \text{ for }t\in(-\varepsilon,\varepsilon).
\]
	The definition of Wulff shape ensures that \(h_{K_t}\leq h_t\) and \(h_{K_0}=h_0\),
hence \(\|h_{K_t}:\mu\|\leq\|h_t:\mu\|\) and \(\|h_{K_0}:\mu\|=\|h_0:\mu\|\). Therefore
	\[\phi(t)\leq\Phi_{k,q,\mu}(K_t)\leq\Phi_{k,q,\mu}(K_0)=\phi(0).\]
	Now, $\phi$ is differentiable and attains maximum at $0$, thanks to
Theorem \ref{mainthm1}. It follows that
	\begin{align*}
		&0=\frac{d}{dt}\Big|_{t=0}\phi(t)\\
		&=\frac{W_{k,q}(K_0)^{\frac{1}{n-k+kq}-1}}{(n-k-kq)\|h_{K_0}:\mu\|}\int_{\sn}f(v)dF_{k,q}(K_0, v)-\frac{W_{k,q}(K_0)^{\frac{1}{n-k+kq}}}{\|h_{K_0}:\mu\|^2}\int_{\sn}f(v)d\mu(v).
	\end{align*}
	Since \(f\in C(\sn)\) is arbitrary, we conclude that
	\[\frac{\|h_{K_0}:\mu\|}{(n-k-kq)W_{k,q}(K_0)}F_{k,q}(K_0,\cdot)=\mu.\]
	Thus, letting \(K=\lambda K_0\) with
	\[\lambda^{n-k+kq}=\frac{\|h_{K_0}:\mu\|}{(n-k-kq)W_{k,q}(K_0)},\]
	we obtain our desired body $K$.
\end{proof}

Finally, we solve the intersection Minkowski problem.

\begin{thm}
	Suppose \(q>0\). If $\mu$ is a non-zero, finite Borel measure on $\sn$, then there exists a  \(K\in\tk^n\) s.t.
	\[F_{k,q}(K,\cdot)=\mu\]
	if and only if $\mu$ is not concentrated on any closed hemisphere and
	\begin{equation}
		\int_{\sn} v d\mu( v)=0. \label{centroid of mu}
	\end{equation}
\end{thm}

\begin{proof}
	Clearly, the necessary part is just Lemma \ref{necessity of Minkowski}. Next we proceed to show the sufficiency.
By Lemma \ref{trans optimization problem}, it suffices to find a solution in \(\kno\) for the maximization problem:
\[
\sup\{\Phi_{k,q,\mu}(K):K\in \kno\}.
\]
	
	Suppose \(\{K_i\}_{i\geq1}\) is a maximizing sequence for \(\Phi_{k,q,\mu}:\kno\rightarrow\tr.\)
Noting that \(\Phi_{k,q,\mu}(K)\) is homogeneous of degree 0, we can rescale the bodies
so that \(W_{k,q}(K_i)=1\) for all \(i\). So \(K_i\) is just a minimizing sequence for the minimization problem:
	\[
\inf\{\|h_K:\mu\|:W_{k,q}(K)=1,K\in\tk_o^n\}.
\]
	Let \(B_{r^\prime}\) be a centered ball whose radius \(r^\prime\) is chosen such that
\(W_{k,q}(B_{r^\prime})=1\).
Since $K_i$ is a minimizing sequence, when $i$ is large, we have
\[
\|h_{K_i}:\mu\|\leq\|h_{B_{r^\prime}}:\mu\| + |\mu| =(r^\prime+1)|\mu|,
\]
where $|\mu|=\mu(\sn)>0$. Let \(R_i>0\) be the maximum of $\rho_{K_i}$
on $\sn$ related to some \(u_i\in\sn\), i.e.
	\[
R_i=\rho_{K_i}(u_i)=\max_{u\in\sn}\rho_{K_i}(u)\quad\text{ for all }i\geq1.
\]
	Next we show that \(\sup_{i}R_i<\infty.\) Denote by \(l_i\) the segment joining origin
and \(\rho_{K_i}(u_i)u_i\). Clearly,
\[
h_{l_i}( v)=R_i(u_i\cdot  v)_{+}\leq h_{K_i}( v) \quad \text{ for all } v\in\sn,
\]
	where the subscript $``+"$ means the positive part of the function. Because $\mu$ is
	not concentrated on any closed hemisphere, we have
\[
u\mapsto\int_{\sn}(u\cdot v)_+ d\mu( v)>0\quad\text{ for all }u\in\sn.
\]
	Moreover, as a continuous and positive function on the compact set \(\sn\),
there exists a $c>0$ such that \(\int_{\sn}(u\cdot v)_+ d\mu( v)>c>0\). Then, we immediately get
\[
(r^\prime+1)|\mu|\geq\int_{\sn}h_{K_i}( v)d\mu( v)\geq R_i\int_{\sn}(u_i\cdot v)_+d\mu( v)>R_i c.
\]
Hence, \(R_i\leq \frac{(r^\prime+1)}{c}|\mu|\), which means \((K_i)_{i\geq1}\) is bounded.
Then, by Blaschke's selection theorem, there is a subsequence, which still denoted by \((K_i)_{i\geq1}\),
converging to a convex compact set \(K\) that contains the origin. Moreover, \(K\) should have interior points,
because of the assumption \(W_{k,q}(K_i)=1\) and the continuity of \(W_{k,q}(\cdot)\)
with respect to the Hausdorff metric. If the origin is on the boundary $\partial K$, we make a translation
so that $K+x'$ and $K_i+x'$ contain the origin in their interiors.
By assumption \eqref{centroid of mu}, $\|h_K:\mu\|$ is translation invariant in $K$,
since $W_{k,q}(\cdot)$ is also translation invariant, we see that $\Phi_{k,q,\mu}(\cdot)$ is a
translation invariant. Therefore,  $\{K_i+x'\}$ is still a maximizing sequence that converges to
$K+x' \in \kno$.
Thus,  Lemma \ref{trans optimization problem} yields the sufficiency.
\end{proof}

\section{Remarks and Problems}

\subsection{Convergence to Area Measures}

It can be proved that the intersection  measure \(F_{k,q}(K,\cdot)\)  converges to the
$k$th-area measure as $q\to0$ when $K$ has a smooth boundary. Precisely,
let \(K\ \) be a convex body with $C^2$ boundary and positive Gauss curvatures, then
\[
\lim_{q\rightarrow0^+}F_{k,q}(K,\eta)
=\frac{|S^{n-k-1}|}{{n-1\choose k}|S^{n-1}|}\int_{\nu_K^{-1}(\eta)}H_k(z)d\mathcal{H}^{n-1}(z),
\]
for any Borel set \(\eta\subset \sn\),
where $|S^{i-1}|$ denotes the surface area of the unit ball in $\tr^i$ for every positive integer $i$,
and $H_k$ is the $k$-th elementary symmetric functions of principal curvatures,
in particular, $H_2$ is the scalar curvature.  The proof of this convergence is complicated and
requires more techniques in integral geometry, compared to the 1-dimensional case of $k=1$ as shown in
\cite{LXYZ2020}.  It will be done in another paper.

The above fact shows that
the $k$th intersection measure can be arbitrarily close to Aleksandrov's $k$th area measure.
Therefore, studying the convergence of solutions to the intersection Minkowski problem as $q\to 0$
would give a new approach to attacking the long standing  Christoffel-Minkowski problem.

\vspace{5pt}

\subsection{Uniqueness of an Intersection Measure}

It is highly interesting to study the uniqueness of an intersection measure. If $K$ and $L$
are convex bodies in $\rn$ and for fixed $q>0$ and $k=1, \ldots, n-1$,
\[
F_{k,q}(K,\cdot) = F_{k, q}(L,\cdot),
\]
Is it true that $K$ is a translate of $L$?

An affirmative answer to question together with the solution to the intersection Minkowski problem
imply the Brunn-Minkowski-type inequality for fixed $q>0$ and $k=1, \ldots, n-1$,
\[
W_{k, q}(\lambda K + (1-\lambda) L) \ge W_{k,q}^\lambda(K)  W_{k,q}^{1-\lambda}(L), \ \  0<\lambda <1,
\]
with equality if and only if $K$ and $L$ are homothetic.

\subsection{Regularity of the Intersection Minkowski Problem}

If the intersection measure of a convex body has a positive density function of $C^\alpha$, is the convex body
necessarily smooth? This is only known for the special case ($k=0$ or $q=1$) of surface area measure.
Known regularity theory of Monge-Amp\`ere-type equations does not apply to the nonlocal equation \eqref{1.1}.

\subsection{The Logarithmic Intersection Minkowski Problem}

We defined the cone intersection measure $G_{k,q}(K, \cdot)$, but did not have any study of
it in this paper. Several problems can be studied. One problem is to study the concentration
property of the cone intersection measure like that of the cone volume measure, see
\cite{BH16adv, BH17adv, BHP17jdg, HLL, HSW, HL14adv,HP, X1}.
An important problem to solve is the logarithmic intersection  Minkowski problem for
the cone intersection measure, which is a generalization of the logarithmic Minkowski problem,
 see \cite{BLYZ13jams, BHZ, CLZ, Sta1, Sta2, Zhu}.
 Finally, the uniqueness problem of cone intersection measure
and the associated logarithmic Brunn-Minkowski inequality for the intersection integral
are of great interest to study. This is a generalization of the cone-volume measure case,
see \cite{BLYZ12adv, KM, KL, CHLL20, Sar}.

\appendix

\section{ Supplement for the proof of Lemma \ref{lem-dv-p2}.}
\label{appendix:LDT}

Suppose   $ \xi \in G(n,k)$ contains a line-free direction $u$ of $K$, and suppose
\(\{e_1,\cdots,e_{n-1},u\}\) forms an orthonormal basis of $\rn$ where $\{e_1,\ldots,e_{n-k}\}$ spans $\xi^\perp$. We aim to show that,
for $\tH^{n-k}\text{-a.e. }x_1\in \xi^\perp$,
\begin{equation}
	\label{aim-appendixA}
	\nabla V_K(x_1,\xi)=  \int_{x_2\in u^\perp\cap\xi} \nabla_{x_1}X_{K}((x_1,x_2),u)dx_2.
\end{equation}
Here note that $V_K((x_1,x_2),\xi)$ is unchanged as $x_2$ moves in $\xi$, so $\nabla V_K(x_1,\xi)$ is identical to $\nabla_{x_1} V_K(x_1,\xi)$. Recall from \eqref{diff of Xk on slice} that  for $\tH^{n-k}\text{-a.e. }x_1\in \xi^\perp$, $X_K((x_1,x_2),u)$ is differentiable for $\thh^{k-1}$-a.e. $x_2\in \xi\cap{u^\perp}$. In what follows, all statements involving \(\nabla X_K\) are understood to hold at such points.

For our purpose, we first show that for a.e. fixed $x_1\in \xi^\perp$, and
 there holds that
\begin{equation}
	\label{directional diff eq}
	\frac{\partial}{\partial e_i}V_K(x_1,\xi)=\int_{u^\perp\cap\xi}\frac{\partial}{\partial e_i}X_{K}((x_1,x_2),u)dx_2,
\end{equation}
for \(i=1,\cdots,n-k\). We show \eqref{directional diff eq} for $e_1$ and the other cases follow in a same way.
%First, we show that $\frac{\partial}{\partial e_1}X_K(\cdot,u) \in L^1(u^\perp)$.

First notice that for any fixed $z\in u^\perp,$ \(X_K(z+te_1,u)\) is an absolutely continuous function with respect to $t\in\tr.$
%To this end, consider for arbitrary fixed $w\in u^\perp,$
%\[
%f_w(t)=X_K(w+te_1,u) \qquad\text{ for }t\in\tr.
%\]
In fact, the chord function in direction $e_1$ is concave on an interval and vanishes both at the endpoints of the interval and outside the interval, so  is absolutely continuous. Thus $\frac{\partial}{\partial t}X_K(z+te_1,u)$ exists $\tH^1$-a.e. and
\begin{equation}
	\label{unif estimate of line integral}
	\int_{\tr}\absv{{\frac{\partial}{\partial t}X_K(z+te_1,u)}}dt\le 2\sup_{\tr}X_K(z+te_1,u)\le2\sup_{u^\perp}X_K(\cdot,u).
\end{equation}
%\begin{equation}
%	\label{unif estimate of line integral}
%	\int_{\tr}\absv{{\frac{d}{d t}f_w(t)}}dt\le 2\sup_{\tr}f_w\le2\sup_{x\in u^\perp}X_K(x,u).
%\end{equation}
%Therefore
%\[
%\int_{u^\perp}\absv{{\frac{\partial}{\partial e_1}X_K(z,u)}}dz
%= \int_{w\in u^\perp\cap e_1^\perp}\int_{\tr} \absv\frac{d}{d t}f_w(t)} dtdw
%\le 2\sup_{x\in u^\perp}X_K(x,u)\tH^{n-2}(K_u|e_1^\perp)<\infty.
%\]
%so $\frac{\partial}{\partial e_1}X_K(\cdot,u) \in L^1(u^\perp)$.
Next, fix $ y\in\xi^\perp\cap e_1^\perp$, and we show that $\frac{d}{d t}V_K(y+te_1,\xi)$ exists for $\tH^1$-a.e. $t\in\tr$. Applying the absolute continuity of $X_K(\cdot,u)$ in direction \(e_1\) with $z=(y,x_2)$, we have that for $b>a,$
\begin{align*}
	&V_K(y+be_1,\xi)-V_K(y+ae_1,\xi)\\
	&=\int_{u^\perp\cap\xi} X_K((y+be_1,x_2),u)-X_K((y+ae_1,x_2),u) dx_2\\
	&=\int_{u^\perp\cap\xi} \int_{a}^{b} {\frac{\partial}{\partial t}X_K((y+te_1,x_2),u)} dt dx_2.
\end{align*}
By the uniform estimate \eqref{unif estimate of line integral},
\[
\int_{u^\perp\cap \xi}\int_{\tr} \absv{{\frac{\partial}{\partial t}X_K((y+te_1,x_2),u)}} dtdx_2
\le 2\sup_{u^\perp}X_K(\cdot,u)\tH^{k-1}(K_u|\xi)<\infty.
\]
This allows us to apply the Fubini's theorem,
\begin{align*}
	V_K(y+be_1,\xi)-V_K(y+ae_1,\xi) =\int_{a}^{b} \left(\int_{u^\perp\cap\xi} \frac{\partial}{\partial t}X_K((y+te_1,x_2),u) dx_2\right) dt.
\end{align*}
%\begin{align*}
%	V_K(y+be_1,\xi)-V_K(y+ae_1,\xi)
%	&=\int_{a}^{b} \left(\int_{u^\perp\cap\xi} \frac{d}{d t}f_{(y,x_2)}(t) dx_2\right) dt\\
%	&=\int_{a}^{b} \left(\int_{u^\perp\cap\xi} \frac{\partial}{\partial e_1}X_K((y+te_1,x_2),u) dx_2\right) dt.
%\end{align*}
%\begin{align*}
%	&V_K(\hat{x}+be_1,\xi)-V_K(\hat{x}+ae_1,\xi)\\
%	&=\int_{u^\perp\cap\xi} X_K((\hat{x}+be_1,x_2),u)-X_K((\hat{x}+ae_1,x_2),u) dx_2\\
%	&=\int_{u^\perp\cap\xi} \int_{a}^{b} \frac{\partial}{\partial t}f_{\hat{x}+x_2}(t) dt dx_2\\
%	&=\int_{a}^{b} \left(\int_{u^\perp\cap\xi} \frac{\partial}{\partial t}f_{\hat{x}+x_2}(t) dx_2\right) dt\\
%	&=\int_{a}^{b} \left(\int_{u^\perp\cap\xi} \frac{\partial}{\partial e_1}X_K((\hat{x}+te_1,x_2),u) dx_2\right) dt.
%\end{align*}
The Lebesgue fundamental theorem of calculus(or Lebesgue differentiation theorem) yields the existence of $\frac{d}{d t}V_K(y+te_1,\xi)$ for $\tH^1$-a.e. $t\in\tr.$ Therefore, by Fubini's theorem again,  for $\tH^{n-k}$-a.e. $x_1\in\xi^\perp$, $\frac{\partial}{\partial e_1}V_K(x_1,\xi)$ exists and
\[
\frac{\partial}{\partial e_1}V_K(x_1,\xi)=\int_{u^\perp\cap\xi}\frac{\partial}{\partial e_1}X_{K}((x_1,x_2),u)dx_2.
\]

Now, denote
\[
E_i=\left\{ x_1\in\xi^\perp: \frac{\partial}{\partial e_i}V_K(x_1,\xi)\text{ exists and }\eqref{directional diff eq}\text{ holds } \right\}
\quad\text{and}\quad
E=\bigcap_{i=1}^{n-k}E_i
\]
$V_K(\cdot,\xi)$ is a.e. differentiable on $\xi^\perp$ by the concavity of $V_K(\cdot,\xi)^{1/k} $ from the Brunn's concavity principal. So let $D$ be the set of differentiable points of $V_K(\cdot,\xi) $. Finally, we get a full-measure set $D\cap E$ on which \eqref{aim-appendixA} is valid.

\vskip 10pt
\noindent
{\bf Acknowledgements.} \  No AI tools were used for the research and the composition of this paper.

\end{document}